\documentclass[12pt]{amsart}
\usepackage[utf8]{inputenc}
\usepackage{amssymb}   
\usepackage{amsmath}
\usepackage{textcomp}
\usepackage{indentfirst}
\usepackage[tbtags]{mathtools}
\usepackage{amssymb}
\usepackage{amsmath}
\usepackage{amsthm,amscd}
\usepackage[top=1 truein,bottom=1 truein,hmargin={1 truein,1 truein}]{geometry}
\usepackage{url}
\usepackage[all,cmtip]{xy}
\usepackage{verbatim}
\usepackage{tikz,tikz-cd}
\usetikzlibrary{matrix, calc, arrows,decorations.pathmorphing}
\mathtoolsset{showonlyrefs,showmanualtags}
\usepackage{indentfirst}
\usepackage{centernot}
\usepackage{stmaryrd}
\usepackage{hyperref}
\hypersetup{colorlinks=true,
}
\usepackage[english]{babel}

\makeatletter
\newcommand{\xMapsto}[2][]{\ext@arrow 0599{\Mapstofill@}{#1}{#2}}
\def\Mapstofill@{\arrowfill@{\Mapstochar\Relbar}\Relbar\Rightarrow}
\makeatother

\usepackage[linesnumbered,ruled]{algorithm2e}

\usepackage{comment}

\usepackage{ulem}

\SetKwRepeat{Do}{do}{while}

\usetagform{default}
\makeatletter
\newtheorem*{rep@theorem}{\rep@title}
\newcommand{\newreptheorem}[2]{%
\newenvironment{rep#1}[1]{%
 \def\rep@title{#2 \ref{##1}}%
 \begin{rep@theorem}}%
 {\end{rep@theorem}}}
\makeatother

\newtheorem*{rep@proposition}{\rep@title}
\newcommand{\newrepproposition}[2]{%
\newenvironment{rep#1}[1]{%
 \def\rep@title{#2 \ref{##1}}%
 \begin{rep@proposition}}%
 {\end{rep@proposition}}}
\makeatother

\newtheorem{theorem}{Theorem}[section]
\newtheorem{lemma}[theorem]{Lemma}
\newtheorem{proposition}[theorem]{Proposition}
\newtheorem{corollary}[theorem]{Corollary}
\newtheorem{conjecture}[theorem]{Conjecture}

\theoremstyle{definition}
\newtheorem{definition}{Definition}
\newtheorem{remark}[theorem]{Remark}
\newtheorem{example}[theorem]{Example}

\newtheorem{question}[theorem]{Question}

\newcommand{\Kbar}{\ensuremath{\overline {K}}}
\newcommand{\kbar}{\ensuremath{\overline {k}}}

\newcommand{\Z}{\mathbb{Z}}
\newcommand{\Q}{\mathbb{Q}}

\newcommand{\C}{\mathbb{C}}

\newcommand{\Aff}{\mathbb{A}}

\newcommand{\bP}{\mathbb{P}}
\newcommand{\bA}{\mathbb{A}}

\newcommand{\lra}{\longrightarrow}

\newcommand{\fp}{\mathfrak p}

\newcommand{\fo}{\mathfrak o}

\DeclareMathOperator{\rad}{rad}

\DeclareMathOperator{\Gal}{Gal}

\newcommand{\cK}{\mathcal K}

\begin{document}

\title{Towards a Theory of Isogeny for Arboreal Representations}
\author{Wayne Peng}
\author{Thomas J. Tucker}
\begin{abstract}
Inspired by Faltings's isogeny theorem, we study Galois-equivariant
isomorphisms of preimage trees for polynomials $f$ and $g$.
For non-special polynomials over a characteristic-zero field $K$,
balanced periodic $K$-curves under $(f,g)$ give isomorphisms
at non-center $K$-points. In the indecomposable case, this extends to
nonsingular non-center $K$-points on non-fibral periodic $K$-curves
after replacing one coordinate by a suitable $K$-rational iterated preimage.

Assuming the $abc$ and Vojta conjectures, we prove a non-isomorphism
theorem for postcritically infinite polynomials over number fields
when the pair of base points lies on no non-fibral periodic curve.

We then ask how much the iterated splitting fields of non-isomorphic
trees can overlap. For postcritically infinite $f(x)=x^d+c$ over a
number field $K$, with $d>1$ and $c$ a nonunit in $\mathcal{O}_K$,
we show that for any $g\in K[x]$, either
$K_\infty(f,0)\subseteq K_\infty(g,0)$ or $K_\infty(f,0)$ has infinite
degree over their intersection. This partially answers a disjointness
question suggested by Bridy et al.
\end{abstract}
\maketitle

Let $k$ be a number field, let $E_1$ and $E_2$ be elliptic curves over
$k$, let $\ell$ be a prime, and let $T_\ell(E_1)$ and $T_\ell(E_2)$ be
the $\ell$-adic Tate modules of $E_1$ and $E_2$ respectively.  A
famous theorem of Faltings \cite{Faltings} (see also \cite{Tate}) says
that $T_\ell(E_1)$ and $T_\ell(E_2)$ are isomorphic as
$\Z[\Gal(\kbar/k)]$-modules if and only if $E_1$ and $E_2$ are
isogenous.  This is equivalent to saying that $[O,O]$ lies on a curve
in $E_1 \times E_2$ that is invariant under the
multiplication-by-$\ell$ map.  In this paper, we seek to develop
results of a similar nature for trees of inverse images of points
under iteration of polynomials, which may be thought of as a dynamical
analog of the Tate module (see \cite{JB1, JB2}).  The idea roughly is
that the tree of inverse images of points $z_1$ and $z_2$ under
polynomials $f$ and $g$ should be isomorphic if and only if
$(z_1, z_2)$ lies on a particular kind of periodic curve for $(f,g)$.
To describe this notion more precisely, we need some definitions.  We
will work for now over arbitrary fields $K$ of characteristic
0 (though later we will work over number fields for some of our
results).  

For any polynomial $f \in K[x]$ and any $z \in K$, we let
\[ T_f(z) = \bigsqcup_{i=0}^\infty f^{-i}(z) \]
denote the tree of inverse images of $z$ under $f$.  Note that when
$z$ is not post-critical, this forms a regular $d$-ary rooted tree where $d$
is the degree of $f$.  In this paper, we will not restrict to the case
of $z$ that are not post-critical, so $T_f(z)$ is not necessarily
regular (although it is still a rooted tree).

\begin{definition}\label{iso}
  Let $z_1, z_2 \in K$ and let $f,g \in K[x]$.  We write
  \[ T_f(z_1) \cong_K T_g(z_2) \]
  if there is a family of bijections
  \[ \theta_i:  f^{-i}(z_1) \lra g^{-i}(z_2) \]
  for all $i \geq 0$ such that
  \begin{itemize}
  \item[(a)] $\theta_i \circ \sigma = \sigma \circ \theta_i$ for any $\sigma \in
    \Gal(\Kbar/K)$; and
    \item[(b)] $\theta_i \circ f = g \circ \theta_{i+1}$.   
  \end{itemize}
  Condition (a) says that the $\theta_i$ are Galois-equivariant.
  Condition (b) says that the family of $\theta_i$ preserves the tree
  structures of $ T_f(z_1)$ and $T_g(z_2)$.  When $T_f(z_1) \cong_K
  T_g(z_2)$, we say that $T_f(z_1)$ and $ T_g(z_2)$ are
  $K$-isomorphic. 
\end{definition}

We note that if $z_1$ is periodic, then every $z \in T_f(z_1)$ will
appear in $f^{-i}(z_1)$ for infinitely many $i$.  We do not require
that $\theta_i(z) = \theta_j(z)$ for $i \not= j$.  For example,
suppose that $f$ is odd, that $g = - f$, and that $\gamma \not=0$ is a
fixed point of $f$.  Then $f^{-2}(\gamma) \cup f^{-1}(\gamma)$ and
$g^{-2}(\gamma) \cup g^{-1}(\gamma)$ do not have the same cardinality.
Nevertheless, defining $\theta_i(z) = (-1)^{i+1} z$ for $i \geq 0$ gives a
family of maps satisfying Definition \ref{iso}, so $T_f(\gamma)
\cong_K T_g(-\gamma)$.

We say that a curve $C$ in $\Aff^1 \times \Aff^1$ is periodic under
$(f,g)$ if there is an $n$ such that $(f^n, g^n)$ sends $C$ to
itself.  In this paper, a {\em curve} $C$ will be defined to be an
irreducible one-dimensional variety.

We need a few more definitions before stating our main theorems.  As
usual, we say that a polynomial is {\em non-special} if it is not
conjugate to a monomial or a Chebychev polynomial.  We say that a
polynomial is indecomposable if it cannot be written as a composition
of two non-linear polynomials.

\begin{definition}
  Let $f$ and $g$ be non-special polynomials of degree $d > 1$.  We
  say a curve $C$ in $\Aff^1 \times \Aff^1$ is a {\em balanced
    periodic curve} for $(f,g)$ if $C$ is defined by an equation of
  the form $u(x) - v(y) = 0$, where $u$ and $v$ are nonconstant
    polynomials such that $(\deg u, d) = (\deg v, d) = 1$.  A point
    $(z_1,z_2)$ on a balanced curve $C$ is said to be a {\em center} of
    $C$ if $u'(z_1) v'(z_2) = 0$.
\end{definition}

We will see later that the center is unique if it exists (see
Proposition \ref{uni}).

We note that any non-fibral periodic curve of $(f,g)$ for $f$ and $g$ non-special
polynomials of degree $d >1$ is defined by an equation of the
form $u(x) - v(y) = 0$ with $u$ and $v$ having coprime degrees (see
\cite{Pak2}).  The balanced condition gives an additional coprimality
condition relative to $d$.  The situation is different for special
polynomials.  For example, take $f(z) = z^2$ and $g(z) = z^2 -
2$. Then the curve $(t, t + 1/t)$ in $\bP^1 \times \bP^1$ is fixed by
$(f,g)$ but is not defined by an equation of the form
$u(x) - v(y) = 0$ for polynomials $u$ and $v$.  Results similar to
those of this paper should still hold for special polynomials, but the
statements of the result will be different; for example, the map
$\pi(t) = t + 1/t$ ramifies over two points, one of which is not fixed
by $(z^2, z^2 -2)$, so the notion of center becomes more complicated.

\begin{theorem} \label{positive-gen} 
  Let $K$ be a field of characteristic 0 and let $f, g \in K[x]$ be
  non-special polynomials of degree greater than 1.
  Let $C$ be a balanced periodic curve for $(f,g)$ that is defined over
  $K$, and let $(z_1, z_2) \in C(K)$ be a point that is not the center
  of $C$.  Then $T_f(z_1) \cong_K T_g(z_2)$.
\end{theorem}

It is easy to give examples of periodic curves that are not balanced.
For example, consider the curve $(x,f(x))$ for any polynomial $f$.
More generally if $C$ is periodic under $(f,g)$, then the curve
obtained sending every element $(z_1, z_2) $ in $C$ to
$(f^i(z_1), g^j(z_2))$ for any $i,j \geq 0$ will be periodic.  When
$f$ and $g$ are indecomposable, we will see that all periodic curves
can be obtained from balanced periodic curves in this way.  To make
this precise, we need a few more definitions.

\begin{definition}
  Let $f$ and $g$ be non-special polynomials of degree greater than 1.
We define $\psi_{i,j}: \bA^2 \lra \bA^2$ by 
\[ \psi_{i,j} (x,y) = (f^i(x), g^j(y)). \]
\end{definition}

\begin{definition}
  Let $K$ be a field of characteristic 0 and let $f, g \in K[x]$ be
  non-special polynomials of degree greater than 1. We say
  that a curve $C$ in $\Aff^1 \times \Aff^1$ is an {\em almost
    balanced periodic curve} for $(f,g)$ if there is a balanced
  periodic curve $C'$ for $(f,g)$ such that $C = \psi_{i,j}(C')$ for
  some $i, j \geq 0$ with either $i=0$ or $j=0$.  We say that $(z_1,
  z_2)$ is a center of $C$ if $(z_1, z_2)$ is the image of a center of
  $C'$ under $\psi_{i,j}$.
\end{definition}

We say that a curve $C$ in $\Aff^1 \times \Aff^1$ is {\em non-fibral} if it does not map
to a point under projection onto either coordinate.  

\begin{theorem}\label{positive1}
  Let $K$ be a field of characteristic 0 and let $f, g \in K[x]$ be
  indecomposable non-special polynomials of degree greater than 1.
  Let $C$ be a non-fibral periodic curve for $(f,g)$ that is defined
  over $K$.  Then $C$ is an almost balanced periodic curve for $(f,g)$
  and there is an $m \geq 0$ such that for any nonsingular point
  $(z_1, z_2) \in C(K)$ that is not the center of $C$, one of the
  following holds:
  \begin{itemize}
  \item[(a)] there is a $K$-point $\gamma_1 \in f^{-m}(z_1)$ such that
    $T_f(\gamma_1) \cong_K T_g(z_2)$; or
    \item[(b)]   there is a $K$-point $\gamma_2 \in g^{-m}(z_2)$ such that
    $T_f(z_1) \cong_K T_g(\gamma_2)$.
  \end{itemize}      
  
\end{theorem}


We also obtain some results in the opposite direction showing that
trees of inverse images are not isomorphic.  Our main result is
conditional, assuming the $abc$ conjecture (see Conjecture \ref{abc})
and the Vojta conjecture (see Conjecture \ref{Vojta}).

\begin{theorem}\label{non-iso}
  Suppose that the Vojta conjecture for blow-ups of
  $\bP^1 \times \bP^1$ and the $abc$ conjecture hold.  Let $K$ be a
  number field, let
  $f, g \in K[x]$ be two non-PCF polynomials with
  $\deg f, \deg g > 1$, and let $(z_1, z_2) \in \Aff_K^2$ be a point that
  does not lie on a non-fibral curve that is periodic under $(f,g)$.
  Then $T_f(z_1)$ and $T_g(z_2)$ are not $K$-isomorphic.
 \end{theorem}

 We pose the following question.

 \begin{question}\label{q}
   Let $K$ be a number field and let $f,g \in K[x]$ be non-special
   polynomials of degree greater than 1.  Is it true that
   $T_f(z_1) \cong_K T_g(z_2)$ if and only if
   $(z_1, z_2)$ is a non-center point on a balanced periodic curve for
   $(f,g)$?
\end{question}

We are able to give a positive answer to Question \ref{q} under some
circumstances; see Corollary \ref{yes}.  
 
An outline of the paper is as follows.  In Section \ref{1} we prove
Theorems \ref{positive-gen} and \ref{positive1}.  We use results of
Pakovich \cite{Pak1, Pak2} and Inou \cite{Inou} to classify balanced
periodic curves and then use our classification to construct
isomorphisms.  In Section \ref{2}, we use the technique of \cite{BT1,
  BT2, WNT, QuadFin} to prove Theorem \ref{non-iso} along with some
other results.  Finally, in Section \ref{3} we use some structural
results on iterated wreath products to show that $T_f(z_1)$ and
$T_g(z_2)$ are very far from being isomorphic in some cases. 
 
 As noted at the beginning of this paper, the original motivation for
 studying Galois actions on trees of inverse images was their
 connection with Tate modules of elliptic curves.  It should be
 possible to treat iterated Galois groups of non-identity points on
 products of elliptic curves $E_1 \times E_2$ using inverse images
 under group endomorphisms; the iterated Galois groups attached to
 these group endomorphisms are treated in \cite{JR}. By combining the
 results of Bashmakov \cite{Bash} and Ribet \cite{Ribet} with Faltings' theorem
 \cite{Faltings} one should obtain statements similar in nature to
 those of Theorems \ref{positive-gen} and \ref{non-iso} but
 with no center (since group endomorphisms are unramified) and by very
 different techniques.



\section{Proof of Theorems \ref{positive-gen} and
  \ref{positive1}}\label{1}

We begin by noting that if there is any non-fibral curve that is periodic under $(f,g)$, then $\deg f=\deg g$.  So we will always
assume that $f$ and $g$ are polynomials of the same degree (which we
will usually denote as $d$).  
For a polynomial $f$, we let $\cK_f$ denote the filled Julia set of
$f$, that is the set of all elements in $\C$ that do not go to
infinity under iteration of $f$.  

The following theorem is proved by Pakovich in \cite[Theorem
1.4]{Pak2}.  
\begin{theorem}\label{p2}  Let $f,g$ be non-special polynomials of
  degree $d > 1$, and let  $C$ be a non-fibral, irreducible $(f,g)$-periodic curve of period
  $n$. Then there exist polynomials of coprime degrees $u$ and $v$,
  and a polynomial $p$ such that $C$ is defined by the equation
  $u(x)-v(y)=0$ and the diagram
\begin{equation}\label{uv}
\begin{CD}
(\bP^1)^2 @>(f^{\circ n},g^{\circ n}) >> (\bP^1)^2\\
@VV (u,v) V @VV (u,v) V\\ 
(\bP^1)^2 @> (p,p) >> (\bP^1)^2 \\ 
\end{CD}
\end{equation}
commutes. 
\end{theorem}

We use Theorem \ref{p2} to obtain the following. 

\begin{proposition}\label{from-pak}
  Let $C \subseteq \Aff^1 \times \Aff^1$ be a non-fibral curve that is periodic under
  the action of $(x,y) \mapsto (f(x), g(y))$, where $f$ and $g$ are
  non-special polynomials of degree $d>1$.  Then there are nonconstant
  polynomials $u, v, p_1, p_2$ and a positive integer $n$ such that
  \begin{enumerate}
  \item[(a)] $u \circ f = p_1 \circ u$;
  \item[(b)] $v \circ g = p_2 \circ v$;
  \item[(c)] $\gcd(\deg u,\deg v) = 1$;
  \item[(d)] $C$ is defined by the equation $u(x) - v(y) = 0$; 
  \item[(e)]  $p_1^n = p_2^n$; and
  \item[(f)]  $(f,g) (C)$ is defined by an equation of the form
    $\mu \circ u(x) - v(y) = 0$ where $\mu$ is a symmetry of the Julia
    set of the $p_i$.
  \end{enumerate}
\end{proposition}
\begin{proof}
 Let $u$ and $v$ be as in Theorem \ref{p2}.  Then (c) and (d) clearly
 hold by Theorem \ref{p2}.  Moreover we have
  \begin{equation}\label{u}
u \circ f^n  = p \circ u
\end{equation}
and
\begin{equation}\label{v}
v \circ  g^n =  p \circ v.
\end{equation}
By the first part of \cite[Theorem 1.1]{Pak2}, we must then have
$u^{-1}(\cK_p) = \cK_{f^n}$ and $v^{-1}(\cK_p) =
\cK_{g^n}$.  Since $\cK_{f^n} = \cK_f$ and $\cK_{g^n} = \cK_g$, the
  second part of \cite[Theorem 1.1]{Pak2} implies that there are
  polynomials $p_1$ and $p_2$ such that $u \circ f  =
  p_1 \circ u$ and $v \circ g = p_2 \circ v$.  This means
  that  $u \circ f^n  = p_1^n \circ u$ and $v \circ g^n  =
  p_2^n \circ v$.  We thus have $p_1^n \circ u = p \circ u$ and
 $p_2^n \circ v = p \circ v$, so $p_1^n = p$ and $p_2^n = p$, by right
 cancelativity of surjective functions. Now, since $p_1$ and $p_2$
 have the same Julia set (because they share a common iterate), there is a
 symmetry $\mu$ of the Julia set of the $p_i$ such that $p_2 = \mu
 \circ p_1$ (see \cite{Beardon}).  Applying $(f,g)$ to an element $(x,y)$ on $C$ and
 letting $z = u(x) = v(y)$ we have
 \[ \mu(u(f(x)))  - v(g(y)) = \mu \circ p_1 (z) - p_2 (z) = 0, \]
 as desired.
 \end{proof}

The following is proved in \cite[Theorem 8]{Inou}.
\begin{theorem}\label{from-in}
   Let $f(x)$ be a non-special polynomial of degree $d > 1$ and suppose that we
   have $u \circ f= p \circ u$ for polynomials $p$ and $u$ with
   $(\deg u, \deg f) = 1$.  Then there are integers $a, b \geq 1$, a
   polynomial $h$, and affine automorphisms $\sigma, \tau$ such that
   we have
\begin{itemize}
 \item[(a)] $\sigma f(x) \sigma^{-1}  = h(x^a)
 x^b$;
\item[(b)] $\tau p(x) \tau^{-1} = h(x)^a x^b$
\item[(c)] $\tau u \sigma^{-1} = x^a$.
\end{itemize}
\end{theorem}

We will now use the maps from Theorem \ref{from-in} to construct
isomorphisms.  
 
\begin{proposition}\label{power}
  Let $f(x) = h(x^a) x^b$ and let $p(x) = h(x)^a x^b$, where
  $\gcd(a,\deg f) = 1$.  Let $\gamma \in K^*$.  Then
  \begin{equation}\label{iso1}
    T_f(\gamma) \cong_K T_p(\gamma^a).
  \end{equation}

\end{proposition}
 \begin{proof}
  Let $d$ be the degree of $f$.  Note that $b\equiv d\mod a$, so
  $\gcd(a,b) = \gcd(a,d) = 1$.  We have $x^a \circ f = p \circ x^a$, so
  for each $n$ the map $\theta_n(\alpha) = \alpha^a$ sends
  $f^{-n}(\gamma)$ to $p^{-n}(\gamma^a)$.  These maps commute with the
  action of $\Gal(\Kbar/K)$ and satisfy $\theta_n \circ f = p \circ
  \theta_{n+1}$, so it suffices to show that each $\theta_n$ is a
  bijection.

  Let $\beta \in p^{-n}(\gamma^a)$.  Since $b \geq 1$, we have $p(0) = 0$,
  and since $\gamma \not= 0$, it follows that $\beta \not= 0$.  Choose
  $\alpha$ with $\alpha^a = \beta$; the elements of $\theta_n^{-1}(\beta)$
  are then among the $a$ distinct points $\zeta \alpha$ with
  $\zeta^a = 1$.  Since $h(\zeta^a x^a) = h(x^a)$, we have
  $f(\zeta x) = \zeta^b f(x)$, and hence
  $f^n(\zeta x) = \zeta^{b^n} f^n(x)$.  Moreover,
  $f^n(\alpha)^a = p^n(\alpha^a) = \gamma^a$, so
  $f^n(\alpha) = \eta \gamma$ for some $\eta$ with $\eta^a = 1$.  Since
  $\gcd(a, b) = 1$, the map $\zeta \mapsto \zeta^{b^n}$ is a bijection
  on the $a$-th roots of unity, so there is exactly one $\zeta$ with
  $f^n(\zeta \alpha) = \zeta^{b^n} \eta \gamma = \gamma$.  Thus $\beta$
  has exactly one preimage in $f^{-n}(\gamma)$ under $\theta_n$, so
  $\theta_n$ is a bijection.
   \end{proof}

\begin{proposition}\label{symmetry}
  Let $p_1, p_2 \in K[x]$ be polynomials of degree greater than 1.
  Suppose that there is an $m$ such that $p_1^m = p_2^m$. Then
  for any $\gamma \in K$, we have
  $T_{p_1}(\gamma) \cong_K T_{p_2}(\gamma)$.
\end{proposition}
\begin{proof}
  After an affine change of coordinates, we can assume that $p_1$ is
  in normal form $p_1 = a_d x^d + a_{d-2} x^{d-2} + \dots + a_0$.  Note that this affine transformation may be defined over $K$ (since
  we do not require $a_d$ to be 1). Then we have $p_2 = \xi p_1$ for
  some root of unity $\xi\in K$, and we may write
  \begin{equation}
    p_1(x) = h(x^a) x^b
  \end{equation}
  where $\xi^a = 1$ (see \cite{Beardon}, for example).  We have
  $p_1(\xi x) = \xi^b p_1(x)$, so by induction we see that
  $p_1^n(\xi x) = \xi^{b^n} p_1^n(x)$ and
  $p_2^n(x) = \xi^{\sum_{\ell = 0}^{n-1} b^\ell} p_1^n(x)$ for all
  $n\geq 1$.  There is an $m$ such that $p_1^m =p _2^m$ by
  hypothesis, so we see that the order of $\xi$ must be prime to  $b$, because $\xi^{\sum_{\ell = 0}^{m-1} b^\ell} = 1$.  Since $b$
  is prime to the order of $\xi$, we see that for each $n$, there is a
  $\zeta_n \in \langle \xi \rangle$ such that
  $\zeta_n^{b^n} = \xi^{\sum_{\ell = 0}^{n-1} b^\ell}$.  Then
  $p_1^n(\zeta_n x) = p_2^n(x)$, so we see that
  $\zeta_n w \in p_1^{-n}(\gamma)$ for any $w \in p_2^{-n}(\gamma)$.  Thus,
  letting $\theta_n(w) = \zeta_n w$ gives a bijection
  \[ \theta_n: p_2^{-n}(\gamma) \overset{\sim}{\lra}
    p_1^{-n}(\gamma) \] that commutes with the action of
  $\Gal(\Kbar/K)$, since $\zeta_n \in K$.  It remains only
  to show that $\theta_{n-1} \circ p_2 = p_1 \circ \theta_n$.  We have
  $\theta_{n-1} \circ p_2 = \zeta_{n-1} \xi p_1$ and
  $p_1 \circ \theta_n = \zeta_n^b p_1$, so we need only show that
  $\zeta_n^b = \zeta_{n-1} \xi$.  Raising both sides to $b^{n-1}$, we
  obtain
  \[ (\zeta_n^b)^{b^{n-1}} = \xi^{\sum_{\ell=0}^{n-1} b^\ell}  =
    \xi^{\sum_{\ell=0}^{n-2} b^\ell} \xi^{b^{n-1}} =
    \zeta_{n-1}^{b^{n-1}} \xi^{b^{n-1}} = (\zeta_{n-1} \xi)^{b^{n-1}}. \]
   Since $b$ is prime to the order of $\xi$ and $\zeta_{n-1}, \zeta_n$ are powers of $\xi$, we conclude that $\zeta_n^b =
   \zeta_{n-1} \xi$, and our proof is complete.  
 \end{proof}

 Now we will prove that any balanced periodic curve has a specific
 form.  This implies that the center of a balanced periodic curve is
 unique.  
\begin{proposition}\label{uni}
  Let $f$ and $g$ be non-special polynomials.  Let $C$ be a balanced
  periodic curve for $(f,g)$, defined by $u(x) - v(y) = 0$.  Then, up to
  a change of coordinates of the form $(\rho_1, \rho_2)$, for
  $\rho_1, \rho_2$ affine linear, the curve $C$ can be defined by an
  equation of the form $x^{a_1} - \gamma y^{a_2} = 0$ for some coprime
  $a_1, a_2$ and some nonzero $\gamma$.  Thus, there is at most one
  point $(x,y)$ on $C$ such that $u'(x) v'(y) = 0$ when $a_1$ or $a_2$
  is greater than 1, and no such points when $a_1 = a_2 = 1$.
\end{proposition}
\begin{proof}
  Let $n$ be the period of $C$ under $(f,g)$.  By Theorem \ref{p2},
  we may take $u$ and $v$ to have coprime degrees, with
  $u \circ f^n = p \circ u$ and $v \circ g^n = p \circ v$ for some
  polynomial $p$.  Since $C$ is balanced, $\deg u$ and $\deg v$ are
  prime to $d^n = \deg f^n = \deg g^n$.  Applying Theorem
  \ref{from-in} to these two semiconjugacies, we obtain integers
  $a_1, a_2, b_1, b_2 \geq 1$, polynomials $h_1, h_2$, and affine
  automorphisms $\sigma_1, \sigma_2, \tau_1, \tau_2$ such that
  $u = \tau_1^{-1} \circ x^{a_1} \circ \sigma_1$,
  $v = \tau_2^{-1} \circ x^{a_2} \circ \sigma_2$,
  $\tau_1 p \tau_1^{-1} = h_1(x)^{a_1} x^{b_1}$ and
  $\tau_2 p \tau_2^{-1} = h_2(x)^{a_2} x^{b_2}$.  Here $a_1 = \deg u$
  and $a_2 = \deg v$ are coprime.  We may assume without loss of
  generality that $a_2 \geq a_1$, and we take $\rho_i = \sigma_i$.
  After changing coordinates by $(\sigma_1, \sigma_2)$, the curve $C$
  is defined by $\tau_1^{-1}(x^{a_1}) = \tau_2^{-1}(y^{a_2})$.

  If $a_1 = 1$, write $\tau_1^{-1}(x) = s_1 x + \beta_1$ and
  $\tau_2^{-1}(x) = s_2 x + \beta_2$.  Our equation becomes
  \[ s_1 x + \beta_1 = s_2 y^{a_2} + \beta_2, \]
  and after the further affine change of the $x$-coordinate
  $x \mapsto s_1 x + \beta_1 - \beta_2$ it becomes $x = s_2 y^{a_2}$,
  and we are done.

  Now suppose that $a_1 \geq 2$.  Then $a_2 \geq 3$, since
  $\gcd(a_1, a_2) = 1$ and $a_2 \geq a_1$.  Let
  $\theta(x) = h_1(x)^{a_1} x^{b_1}$, let $M$ be its degree, and let
  $\tau = \tau_1 \tau_2^{-1}$, so that
  $\theta = \tau \circ h_2(x)^{a_2} x^{b_2} \circ \tau^{-1}$.  The set
  $\theta^{-1}(0)$ contains at most $(M-1)/2 + 1$ points, since every
  root of $h_1$ has multiplicity at least $a_1 \geq 2$ as a root of
  $\theta$.  Suppose that $\alpha = \tau(0) \not= 0$.  Then
  $\theta^{-1}(\alpha)$ is the image under $\tau$ of the zero set of
  $h_2(x)^{a_2} x^{b_2}$, so it contains at most $(M-1)/3 + 1$ points,
  since $a_2 \geq 3$.  But then $\theta^{-1}(\{ 0, \alpha \})$ contains
  at most
  \[ (M-1) / 2 + (M-1) /3 + 2 < M + 1 \]
  points, which contradicts the Riemann--Hurwitz formula.  Thus we must
  have $\tau_1 \tau_2^{-1}(0) = 0$, that is,
  $\tau_1^{-1}(0) = \tau_2^{-1}(0)$.  Writing
  $\tau_1^{-1}(x) = s_1 x + \beta$ and $\tau_2^{-1}(x) = s_2 x + \beta$,
  our equation becomes
  \[ s_1 x^{a_1} - s_2 y^{a_2} = 0, \]
  as desired.  This means that we can write our original $u$ and $v$ in
  the forms $u(x) = s_1 \rho_1(x)^{a_1} + \beta$ and
  $v(y) = s_2 \rho_2(y)^{a_2} + \beta$.  Hence the only point of $C$ with
  $u'(x) v'(y) = 0$ is $(\rho_1^{-1}(0), \rho_2^{-1}(0))$.
\end{proof}

Now, we will show that the center of a balanced curve for $(f,g)$ is
always fixed by $(f,g)$.  

\begin{proposition}\label{fix}
  Let $p(x) = h(x)^a x^b$ be a non-special polynomial, where $h$ is a
  nonconstant polynomial, $a \geq 2$, $b \geq 1$, and $\gcd(a,b) = 1$.
  Then any symmetry of the Julia set of $p$ fixes 0.
\end{proposition}

\begin{proof}
  Let $d = \deg p$, and let $\Sigma$ be the group of symmetries of the
  Julia set of $p$.  We use the following facts from \cite{Beardon}.
  Since $p$ is not conjugate to a monomial, $\Sigma$ is a finite cyclic
  group of rotations about a common point $c$; in particular, a
  nontrivial element of $\Sigma$ has $c$ as its unique fixed point.
  If $s = \# \Sigma$, then $\tau p \tau^{-1}$ has the form
  $x^r q(x^s)$ for some $r \geq 0$ and some polynomial $q$, where
  $\tau(x) = x - c$.  Finally, for every $\mu \in \Sigma$ there is an
  integer $i \geq 0$ such that
  \begin{equation}\label{i}
    p \circ \mu = \mu^i \circ p.
  \end{equation}
  We will also use the Riemann--Hurwitz formula for polynomials in the
  form $\sum_{y \in \Kbar} \bigl(d - \# p^{-1}(y)\bigr) = d - 1$.  In
  particular, if $y_1, \dots, y_k \in \Kbar$ are distinct, then
  $\sum_{j=1}^k \# p^{-1}(y_j) \geq (k-1) d + 1$.

  Let $\mu \in \Sigma$ be nontrivial; it suffices to show that $c = 0$.
  Let $\omega = \mu^i$, so that $p \circ \mu = \omega \circ p$.  Since
  $\mu$ is an affine bijection, this relation shows that $\mu$ maps
  $p^{-1}(y)$ bijectively onto $p^{-1}(\omega(y))$ for every $y$,
  preserving the local degree of $p$ at each point.

  The multiplicity of $0$ as a root of $p$ is
  $m_0 = b + a \operatorname{ord}_0(h)$, which is not divisible by $a$,
  since $a \geq 2$ and $\gcd(a,b) = 1$.  Every other root of $p$ has
  multiplicity divisible by $a$.  Thus $0$ is the only point of
  $p^{-1}(0)$ at which the local degree of $p$ is not divisible by $a$.
  Note also that
  \begin{equation}\label{count}
    \#p^{-1}(0) \leq 1 + \frac{d - m_0}{a} \leq 1 + \frac{d-1}{2} =
    \frac{d+1}{2},
  \end{equation}
  with equality in the second inequality only if $a = 2$ and $m_0 = 1$,
  in which case $b = 1$.

  \emph{Case 1: $\omega$ is the identity.}  Then $\mu$ maps $p^{-1}(0)$
  to itself, preserving local degrees, so $\mu(0) = 0$ by the previous
  paragraph.  Since $\mu$ is a nontrivial rotation about $c$, this
  gives $c = 0$.

  \emph{Case 2: $\omega$ is not the identity and $\omega(0) = 0$.}  Then
  $0$ is the unique fixed point of the nontrivial rotation $\omega$, so
  $c = 0$.

  \emph{Case 3: $\omega(0) \not= 0$.}  The fibre
  $p^{-1}(\omega(0)) = \mu(p^{-1}(0))$ has the same number of points as
  $p^{-1}(0)$, so by Riemann--Hurwitz and \eqref{count},
  \[ d + 1 \leq \#p^{-1}(0) + \#p^{-1}(\omega(0)) = 2\, \#p^{-1}(0)
    \leq d + 1. \]
  Hence equality holds throughout, so $a = 2$ and $b = 1$, and
  $\#p^{-1}(0) = (d+1)/2$.  In particular, $p(x) = h(x)^2 x$ and
  $d = 2 \deg h + 1$ is odd.  We now distinguish two subcases according
  to the parity of the order of $\mu$.

  Suppose first that $\mu$ has even order.  Then $s = \#\Sigma$ is even,
  so $\tau p \tau^{-1} = x^r q(x^s)$ has the form $\theta(x^2) x^e$ with
  $\theta(y) = q(y^{s/2})$ and $e = r$.  It follows that
  \begin{equation}\label{theta}
    x^2 \circ \tau p \tau^{-1} = \theta(x)^2 x^e \circ x^2.
  \end{equation}
  Let $F(x) = h(x^2) x$, so that $x^2 \circ F = p \circ x^2$.  Since
  $p$ is non-special, so is $F$, by \cite[Theorem 4.4]{Pak2}.  Let
  $U = x^2 \circ \tau \circ x^2 = (x^2 - c)^2$.  Using
  \eqref{theta}, we get
  \[ U \circ F = x^2 \circ \tau \circ p \circ x^2 = x^2 \circ (\tau p
    \tau^{-1}) \circ \tau \circ x^2 = \theta(x)^2 x^e \circ U. \]
  Since $\deg F = d$ is odd, it is prime to $\deg U = 4$, so by
  Theorem \ref{from-in}, $U$ is of the form
  $\tau'^{-1} \circ x^4 \circ \sigma'$ for some affine automorphisms
  $\sigma'$ and $\tau'$.  In particular, $U$ has only one critical
  point.  The critical points of $U = (x^2 - c)^2$ are $0$ and the
  square roots of $c$, so $c = 0$.

  Suppose now that $\mu$ has odd order.  Since $\omega = \mu^i$ is not
  the identity and has odd order, $\omega^2$ is not the identity
  either.  Applying \eqref{i} twice gives
  $p \circ \mu^2 = \omega^2 \circ p$, so the fibre
  $p^{-1}(\omega^2(0)) = \mu^2(p^{-1}(0))$ also has $(d+1)/2$ points.
  The three points $0$, $\omega(0)$ and $\omega^2(0)$ are distinct.
  Indeed, $\omega(0) \not= 0$ by assumption.  If $\omega^2(0) = 0$, then
  $0$ is the fixed point of the nontrivial rotation $\omega^2$, so
  $0 = c$ and $\omega(0) = 0$, a contradiction.  If
  $\omega^2(0) = \omega(0)$, then $\omega(0)$ is fixed by $\omega$, so
  $\omega(0) = c$, and applying $\omega^{-1}$ gives $0 = c$, again a
  contradiction.  By Riemann--Hurwitz applied to these three points,
  \[ 2d + 1 \leq 3 \cdot \frac{d+1}{2}, \]
  which is false since $d > 1$.  So this subcase cannot occur.

  In all cases $c = 0$, so every symmetry of the Julia set of $p$
  fixes $0$.
\end{proof}

This gives us the following.
\begin{corollary}\label{fixed}
Let $C$ be a balanced curve that is periodic under $(f,g)$, where $f$
and $g$ are non-linear, non-special polynomials.  If $(z_1,
z_2)$ is the center of $C$, then
\[ (f(z_1), g(z_2)) = (z_1, z_2). \]
\end{corollary}
\begin{proof}
  By Proposition \ref{uni}, we can choose coordinates so that $u(x) =
  x^{a_1}$ and $v(y) = \gamma y^{a_2}$ for some $a_1, a_2$.  If $a_1 =
  a_2 = 1$, then there is no center.  Thus, we may assume without loss of
  generality that $a_1 > 1$ and that the center is $(0,0)$.   By Theorem \ref{from-in} we have
  $u \circ f = p_1 \circ u$ where $p_1$ has the form $h(x)^{a_1}
  x^{b_1}$ with $a_1 > 1$.
  Thus $f(0) = 0$ since $u \circ f = p_1 \circ u$ gives $f(0)^{a_1}=
  0$.  
By \cite[Theorem 4.4]{Pak2}, the polynomial $p_1$ must be non-special.
We have $p_2 = \mu p_1 $ for some symmetry $\mu$ of the Julia
set of $p_1$ by Proposition \ref{from-pak} and \cite{Beardon}.  By
Proposition \ref{fix}, $\mu$ fixes 0, so $p_2$ must fix 0 as well, which gives $g(0)^{a_2} = 0$,  so $g(0) =
0$.   
  
\end{proof}

Now we are ready to prove Theorem \ref{positive-gen}

\begin{proof}[Proof of Theorem \ref{positive-gen}]
  Let $d$ be the common degree of $f$ and $g$, and let $u$, $v$, $p_1$
  and $p_2$ be as in Proposition \ref{from-pak}.  Thus $C$ is defined
  by $u(x) - v(y) = 0$, we have $u \circ f = p_1 \circ u$ and
  $v \circ g = p_2 \circ v$, and $p_1^N = p_2^N$, where $N$ is the
  period of $C$, so that $(f^N, g^N)(C) = C$.  Since $C$ is balanced,
  $\deg u$ and $\deg v$ are prime to $d$.  Let
  $w = u(z_1) = v(z_2)$.

  We first show that for every $n \geq 0$, the polynomial $u$ restricts
  to a bijection from $f^{-n}(z_1)$ to $p_1^{-n}(w)$.  Since
  $u \circ f^n = p_1^n \circ u$, the polynomial $u$ maps
  $f^{-n}(z_1)$ into $p_1^{-n}(w)$.  If $\deg u = 1$, then $u$ is a
  bijection of $\Aff^1$ and the claim is clear.  Otherwise, by Theorem
  \ref{from-in}, there are integers $a, b \geq 1$, a polynomial $h$,
  and affine automorphisms $\sigma$ and $\tau$ such that
  $\sigma f \sigma^{-1} = h(x^a) x^b$,
  $\tau p_1 \tau^{-1} = h(x)^a x^b$, and
  $u = \tau^{-1} \circ x^a \circ \sigma$.  The only critical point of
  $u$ is $\sigma^{-1}(0)$.  Since $(z_1, z_2)$ is not the center of
  $C$, we have $u'(z_1) \not= 0$, so $\sigma(z_1) \not= 0$.  The proof
  of Proposition \ref{power} shows that for any $\gamma \in \Kbar^*$
  and any $n$, the map $x \mapsto x^a$ is a bijection from
  $(\sigma f \sigma^{-1})^{-n}(\gamma)$ to
  $(\tau p_1 \tau^{-1})^{-n}(\gamma^a)$.  Taking
  $\gamma = \sigma(z_1)$ and conjugating back gives the claim.  In the
  same way, since $v'(z_2) \not= 0$, the polynomial $v$ restricts to a
  bijection from $g^{-n}(z_2)$ to $p_2^{-n}(w)$ for every $n$.

  For $m \geq 0$, let $C_m = (f^m, g^m)(C)$.  Each $C_m$ is defined over
  $K$, since $C$, $f$ and $g$ are, and $C_{m+N} = C_m$.  The
  polynomials $p_1^m$ and $p_2^m$ have the same degree and a common
  iterate, so they have the same Julia set, and hence there is an
  affine automorphism $\mu_m$ with $p_2^m = \mu_m \circ p_1^m$ (see
  \cite{Beardon}).  For $(x,y) \in C$, we have
  \[ v(g^m(y)) = p_2^m(v(y)) = \mu_m(p_1^m(u(x))) =
    \mu_m(u(f^m(x))), \] so $C_m$ is contained in, and hence equal to,
  the irreducible curve defined by $v(y) = \mu_m(u(x))$.

  Now fix $n \geq 0$, choose a multiple $M$ of $N$ with $M \geq n$, and
  let $\mu = \mu_{M-n}$.  Then
  \[ p_2^n \circ \mu \circ p_1^{M-n} = p_2^n \circ p_2^{M-n} = p_2^M
    = p_1^M = p_1^n \circ p_1^{M-n}, \] and since $p_1^{M-n}$ is
  surjective, we get $p_2^n \circ \mu = p_1^n$.  Hence $\mu$ maps
  $p_1^{-n}(w)$ into $p_2^{-n}(w)$, and $\mu^{-1}$ maps $p_2^{-n}(w)$
  into $p_1^{-n}(w)$, so $\mu$ restricts to a bijection between these
  sets.  Combining this with the bijections above, we obtain a
  bijection
  \[ \theta_n = (v|_{g^{-n}(z_2)})^{-1} \circ \mu \circ u \colon
    f^{-n}(z_1) \lra g^{-n}(z_2). \] By construction, for
  $\alpha \in f^{-n}(z_1)$, the point $\theta_n(\alpha)$ is the unique
  $\beta \in g^{-n}(z_2)$ such that $v(\beta) = \mu(u(\alpha))$, that
  is, such that $(\alpha, \beta) \in C_{M-n}$.  In particular, since
  $C_{M-n}$ depends only on the class of $M - n$ modulo $N$, the map
  $\theta_n$ does not depend on the choice of $M$.

  We now check the two conditions of Definition \ref{iso}.  Let
  $\sigma \in \Gal(\Kbar/K)$ and $\alpha \in f^{-n}(z_1)$, and let
  $\beta = \theta_n(\alpha)$.  Since $z_1$, $z_2$, $f$, $g$ and
  $C_{M-n}$ are all defined over $K$, we have
  $\sigma(\alpha) \in f^{-n}(z_1)$, $\sigma(\beta) \in g^{-n}(z_2)$
  and $(\sigma(\alpha), \sigma(\beta)) \in C_{M-n}$, so
  $\theta_n(\sigma(\alpha)) = \sigma(\theta_n(\alpha))$.  Next, let
  $\alpha \in f^{-(n+1)}(z_1)$, let $\beta = \theta_{n+1}(\alpha)$, and
  choose a multiple $M$ of $N$ with $M \geq n+1$.  Then
  $(\alpha, \beta) \in C_{M-n-1}$, so
  $(f(\alpha), g(\beta)) \in (f,g)(C_{M-n-1}) = C_{M-n}$.  Since
  $f(\alpha) \in f^{-n}(z_1)$ and $g(\beta) \in g^{-n}(z_2)$, this
  shows that $\theta_n(f(\alpha)) = g(\theta_{n+1}(\alpha))$.  Hence
  $T_f(z_1) \cong_K T_g(z_2)$.
\end{proof}

 \subsection{Periodic curves for indecomposable polynomials}

 \begin{lemma}\label{degree}
   Let $\varphi_1, \varphi_2 \in \Kbar[t]$ be polynomials, not both
   constant, and let $C \subseteq \Aff^2$ be the image of the map
   $\varphi = (\varphi_1, \varphi_2) \colon \Aff^1 \lra \Aff^2$.
   Suppose that there are a nonsingular point $P$ of $C$ and
   $t_1 \not= t_2$ in $\Kbar$ such that
   $\varphi(t_1) = \varphi(t_2) = P$.  Then there are polynomials
   $q, r_1, r_2 \in \Kbar[t]$ with $\deg q \geq 2$ such that
   $\varphi_1 = r_1 \circ q$ and $\varphi_2 = r_2 \circ q$.  In
   particular, $\deg q$ divides both $\deg \varphi_1$ and
   $\deg \varphi_2$.
 \end{lemma}
 \begin{proof}
   Since one of the $\varphi_i$ is nonconstant, $\Kbar[t]$ is integral
   over $\Kbar[\varphi_1, \varphi_2]$, so $\varphi$ is a finite
   morphism.  Hence $C$ is a closed irreducible curve and
   $\varphi \colon \Aff^1 \lra C$ is finite and surjective.  Let
   $\widetilde{C}$ be the normalization of $C$ and let
   $\pi \colon \widetilde{C} \lra C$ be the canonical map, which is an
   isomorphism away from the singular points of $C$ (see
   \cite[Exercise II.3.8]{Ha}).  Since $\Aff^1$ is normal, $\varphi$
   factors as $\varphi = \pi \circ q$ for a finite morphism
   $q \colon \Aff^1 \lra \widetilde{C}$.

   The curve $\widetilde{C}$ is smooth and affine, and it is rational
   by L\"uroth's theorem, so its smooth completion is $\bP^1$.  The
   map $q$ extends to $\bar{q} \colon \bP^1 \lra \bP^1$, and since $q$
   is finite we have $\bar{q}^{-1}(\widetilde{C}) = \Aff^1$.  Thus the
   complement of $\widetilde{C}$ in its completion is the single point
   $\bar{q}(\infty)$, so $\widetilde{C} \cong \Aff^1$.  With this
   identification, $q$ is a nonconstant polynomial, and the coordinate
   functions $x$ and $y$ of $C$ pull back to polynomials $r_1$ and
   $r_2$ on $\widetilde{C}$ with $\varphi_1 = r_1 \circ q$ and
   $\varphi_2 = r_2 \circ q$.

   Finally, $\pi$ is an isomorphism over the nonsingular point $P$, so
   $P$ has exactly one preimage $\widetilde{P}$ in $\widetilde{C}$.
   Thus $q(t_1) = q(t_2) = \widetilde{P}$ with $t_1 \not= t_2$.  Since
   a polynomial of degree $1$ is injective, we have $\deg q \geq 2$.
 \end{proof}

\begin{lemma}\label{inj}
  Let $f, g \in K[x]$ be non-special polynomials of degree $d > 1$,
  let $C'$ be a balanced periodic curve for $(f,g)$, let $i, j \geq 0$
  with $i = 0$ or $j = 0$, and let $C = \psi_{i,j}(C')$.  Then every
  nonsingular point of $C$ has exactly one preimage in $C'$ under
  $\psi_{i,j}$.
\end{lemma}
\begin{proof}
  Let $C'$ be defined by $u(x) - v(y) = 0$.  By Proposition
  \ref{uni}, after affine changes of coordinates $\rho_1$ and $\rho_2$
  in $x$ and $y$, the curve $C'$ is defined by
  $x^{a_1} = \gamma y^{a_2}$, where $a_1 = \deg u$ and $a_2 = \deg v$
  are coprime and $\gamma \not= 0$.  Choosing $c \in \Kbar$ with
  $c^{a_1} = \gamma$, we see that $C'$ is the image of the map
  $t \mapsto (\pi_1(t), \pi_2(t))$, where
  $\pi_1(t) = \rho_1^{-1}(c\, t^{a_2})$ and
  $\pi_2(t) = \rho_2^{-1}(t^{a_1})$.  Note that
  $\deg \pi_1 = \deg v$ and $\deg \pi_2 = \deg u$ (see also
  \cite[Theorem 6.24]{Med}).

  Hence $C$ is the image of the map
  $\Phi(t) = (f^i(\pi_1(t)), g^j(\pi_2(t)))$, whose coordinates have
  degrees $d^i \deg v$ and $d^j \deg u$.  Since $i = 0$ or $j = 0$,
  since $\gcd(\deg u, \deg v) = 1$, and since $C'$ is balanced, so
  that $\gcd(\deg u, d) = \gcd(\deg v, d) = 1$, these two degrees are
  coprime.

  Now let $P$ be a nonsingular point of $C$.  It has at least one
  preimage in $C'$ because $\psi_{i,j}(C') = C$.  Suppose that $Q_1$
  and $Q_2$ are distinct preimages of $P$ in $C'$, and choose $t_1$
  and $t_2$ with $(\pi_1(t_k), \pi_2(t_k)) = Q_k$.  Then
  $t_1 \not= t_2$ and $\Phi(t_1) = \Phi(t_2) = P$, so by Lemma
  \ref{degree} there is a polynomial $q$ of degree at least $2$ whose
  degree divides both $d^i \deg v$ and $d^j \deg u$.  This contradicts
  the coprimality of these degrees.
\end{proof}

We now give a classification of periodic curves for indecomposable
non-special polynomials, following \cite{Inou}.

\begin{lemma}\label{decomp-u}
  Let $f$ be an indecomposable non-special polynomial of degree
  $d > 1$, and suppose that $u \circ f = p \circ u$ for some
  nonconstant polynomials $u$ and $p$.  Then either
  \begin{itemize}
  \item[(a)] $\gcd(\deg u, d) = 1$; or
  \item[(b)] there are an integer $m \geq 1$ and a polynomial $u'$
    with $\gcd(\deg u', d) = 1$ such that $u = u' \circ f^m$ and
    $u' \circ f = p \circ u'$.
  \end{itemize}
\end{lemma}
\begin{proof}
  We proceed by induction on $\deg u$.  If $\gcd(\deg u, d) = 1$, then
  (a) holds; in particular this covers the case $\deg u = 1$.  Suppose
  that $\gcd(\deg u, d) > 1$.  Since $f$ is indecomposable,
  \cite[Theorem 7]{Inou} gives a polynomial $u_0$ with
  $u = u_0 \circ f$.  Then
  \[ u_0 \circ f \circ f = u \circ f = p \circ u = p \circ u_0 \circ
    f, \] and since $f$ is surjective on $\Kbar$, we get
  $u_0 \circ f = p \circ u_0$.  Moreover, $u_0$ is nonconstant and
  $\deg u_0 = \deg u / d < \deg u$.  If $\gcd(\deg u_0, d) = 1$, then
  (b) holds with $m = 1$ and $u' = u_0$.  Otherwise, by induction
  there are $m_0 \geq 1$ and $u'$ with $\gcd(\deg u', d) = 1$,
  $u_0 = u' \circ f^{m_0}$ and $u' \circ f = p \circ u'$.  Then
  $u = u' \circ f^{m_0 + 1}$, so (b) holds with $m = m_0 + 1$.
\end{proof}

\begin{proposition}\label{almost}
  Let $C$ be a non-fibral curve that is periodic under $(f,g)$, where
  $f$ and $g$ are indecomposable non-special polynomials of degree
  $d > 1$.  Then there are a balanced periodic curve $C'$ for $(f,g)$
  and an integer $\ell \geq 0$ such that $\psi_{\ell,0}(C') = C$ or
  $\psi_{0,\ell}(C') = C$.  In particular, $C$ is an almost balanced
  periodic curve for $(f,g)$.  If $f, g \in K[x]$ and $C$ is defined
  over $K$, then $C'$ can be chosen to be defined over $K$.
\end{proposition}
\begin{proof}
  Let $u, v, p_1, p_2$ and $n$ be as in Proposition \ref{from-pak}, so
  that $C$ is defined by $u(x) - v(y) = 0$.  Applying Lemma
  \ref{decomp-u} to $u \circ f = p_1 \circ u$ and to
  $v \circ g = p_2 \circ v$, we may write $u = u' \circ f^i$ and
  $v = v' \circ g^j$ for some $i, j \geq 0$, where $\deg u'$ and
  $\deg v'$ are prime to $d$, $u' \circ f = p_1 \circ u'$ and
  $v' \circ g = p_2 \circ v'$.  (In case (a) of Lemma \ref{decomp-u}
  we take $u' = u$ and $i = 0$, and similarly for $v$.)  The integers
  $i$ and $j$ cannot both be positive, since otherwise $d$ would
  divide both $\deg u$ and $\deg v$, contradicting
  $\gcd(\deg u, \deg v) = 1$.  If $i = j = 0$, then $C$ is balanced
  and we may take $C' = C$ and $\ell = 0$.

  Suppose that $i > 0$, so that $j = 0$ and $v' = v$.  Let $C_0$ be the
  curve defined by $u'(x) - v(y) = 0$.  Since $\deg u'$ divides
  $\deg u$, the degrees of $u'$ and $v$ are coprime, so
  $u'(x) - v(y)$ is irreducible.  We claim that $C_0$ is a balanced
  periodic curve.  It is balanced because $\deg u'$ and $\deg v$ are
  prime to $d$.  By Proposition \ref{from-pak}(e), we have
  $p_1^n = p_2^n$, so for every $(x,y) \in C_0$ we have
  \[ u'(f^n(x)) = p_1^n(u'(x)) = p_1^n(v(y)) = p_2^n(v(y)) =
    v(g^n(y)). \] Thus $(f^n, g^n)(C_0) \subseteq C_0$.  Since
  $(f^n, g^n)$ is a finite map, $(f^n, g^n)(C_0)$ is an irreducible
  closed curve, so $(f^n, g^n)(C_0) = C_0$.  Moreover, every iterate
  of $C_0$ under $(f,g)$ is again a balanced periodic curve.  Indeed,
  by Proposition \ref{from-pak}(f) applied to $C_0$, the curve
  $(f,g)(C_0)$ is defined by an equation of the form
  $\mu \circ U(x) - V(y) = 0$, where $U(x) - V(y) = 0$ defines $C_0$
  and $\mu$ is affine linear.  Here $\deg U = \deg u'$ and
  $\deg V = \deg v$, since these are the degrees of the two coordinate
  projections of $C_0$.

  Now choose $k \geq 1$ with $kn \geq i$, and let
  $C' = (f,g)^{kn - i}(C_0)$.  Then $C'$ is a balanced periodic curve
  and $(f^i, g^i)(C') = (f,g)^{kn}(C_0) = C_0$.  Hence $C'$ is
  contained in
  \[ D = (f^i, g^i)^{-1}(C_0) = \{ (x,y) : u'(f^i(x)) = v(g^i(y))
    \}. \] Since $C$ is defined by $u'(f^i(x)) = v(y)$ and
  $\psi_{0,i}(x,y) = (x, g^i(y))$, the set $D$ is also equal to
  $\psi_{0,i}^{-1}(C)$.  Thus $\psi_{0,i}(C') \subseteq C$.  Since
  $\psi_{0,i}$ is a finite map, $\psi_{0,i}(C')$ is an irreducible
  closed curve, so $\psi_{0,i}(C') = C$.  This proves the proposition
  with $\ell = i$.

  If instead $j > 0$, the same argument with the roles of $f$ and $g$
  exchanged gives a balanced periodic curve $C'$ with
  $\psi_{j,0}(C') = C$.

  Finally, suppose that $f, g \in K[x]$ and that $C$ is defined over
  $K$.  If $i = j = 0$, then $C' = C$ is defined over $K$.  Suppose
  that $i > 0$, and let $\sigma \in \Gal(\Kbar/K)$.  Since $\deg u$
  and $\deg v$ are coprime, the polynomial $u(x) - v(y)$ is
  irreducible, so it generates the ideal of $C$.  Since
  $\sigma(C) = C$, it follows that
  $\sigma u(x) - \sigma v(y) = \lambda\,(u(x) - v(y))$ for some
  $\lambda \in \Kbar^*$, where $\sigma u$ and $\sigma v$ denote the
  polynomials obtained by applying $\sigma$ to the coefficients.
  Comparing the parts depending only on $x$ and only on $y$, we get
  $\sigma u = \lambda u + c$ and $\sigma v = \lambda v + c$ for some
  $c \in \Kbar$.  Since $f$ has coefficients in $K$, we have
  \[ \sigma u' \circ f^i = \sigma(u' \circ f^i) = \sigma u = (\lambda
    u' + c) \circ f^i, \] and since $f^i$ is surjective on $\Kbar$,
  this gives $\sigma u' = \lambda u' + c$.  Recall that $v' = v$.
  Hence $\sigma(u'(x) - v(y)) = \lambda\,(u'(x) - v(y))$, so
  $\sigma(C_0) = C_0$.  Thus $C_0$ is defined over $K$, and therefore
  so is $C' = (f,g)^{kn-i}(C_0)$, which is the image of $C_0$ under a
  morphism defined over $K$.  The case $j > 0$ is the same.
\end{proof}

\begin{corollary}\label{psi}
  Let $C$ be a non-fibral curve that is periodic under $(f,g)$, where
  $f, g \in K[x]$ are indecomposable non-special polynomials of degree
  $d > 1$.  Let $C'$ and $\ell$ be as in Proposition \ref{almost}, and
  let $\psi = \psi_{\ell, 0}$ or $\psi = \psi_{0, \ell}$ accordingly.
  Then every nonsingular point $(x,y)$ of $C$ has exactly one preimage
  $(x', y')$ in $C'$ under $\psi$.  If moreover $C$ is defined over
  $K$, $C'$ is chosen to be defined over $K$ as in Proposition
  \ref{almost}, and $(x,y) \in C(K)$, then $(x', y') \in C'(K)$.
\end{corollary}
\begin{proof}
  The first statement is Lemma \ref{inj}.  Suppose that $C$ and $C'$
  are defined over $K$ and that $(x,y) \in C(K)$, and let
  $\sigma \in \Gal(\Kbar/K)$.  Then $\sigma(x', y') \in C'$, and
  since $\psi$ is defined over $K$, we have
  $\psi(\sigma(x', y')) = \sigma(\psi(x', y')) = (x,y)$.  By
  uniqueness, $\sigma(x', y') = (x', y')$.  Hence
  $(x', y') \in C'(K)$.
\end{proof}

\begin{proof}[Proof of Theorem \ref{positive1}]
  By Proposition \ref{almost}, there are a balanced periodic curve
  $C'$ defined over $K$ and an integer $\ell \geq 0$ such that
  $C = \psi(C')$, where $\psi = \psi_{\ell,0}$ or
  $\psi = \psi_{0,\ell}$.  In particular, $C$ is almost balanced.  Let
  $m = \ell$, and let $(z_1, z_2) \in C(K)$ be a nonsingular point of
  $C$ that is not the center of $C$.  By Corollary \ref{psi}, there is
  a point $(y_1, y_2) \in C'(K)$ with $\psi(y_1, y_2) = (z_1, z_2)$.  The point $(y_1, y_2)$ is not the center of $C'$,
  since otherwise $(z_1, z_2)$ would be the image of the center of
  $C'$ under $\psi$, which is by definition the center of $C$.
  Applying Theorem \ref{positive-gen} to $(y_1, y_2)$ gives
  $T_f(y_1) \cong_K T_g(y_2)$.

  If $\psi = \psi_{\ell,0}$, then $f^\ell(y_1) = z_1$ and $y_2 = z_2$, so
  $\gamma_1 = y_1$ is a $K$-point of $f^{-m}(z_1)$ with
  $T_f(\gamma_1) \cong_K T_g(z_2)$; this is (a).  If
  $\psi = \psi_{0,\ell}$, then $y_1 = z_1$ and $g^\ell(y_2) = z_2$, so
  $\gamma_2 = y_2$ is a $K$-point of $g^{-m}(z_2)$ with
  $T_f(z_1) \cong_K T_g(\gamma_2)$; this is (b).
\end{proof}


\begin{proposition}\label{unb}
  Let $K$ be a number field, let $f \in K[x]$ be a polynomial of
  degree $d > 1$, and let $z \in K$ be a point that is not periodic
  under $f$.  Then for every $\ell \geq 1$, the trees $T_f(z)$ and
  $T_f(f^\ell(z))$ are not $K$-isomorphic.
\end{proposition}
\begin{proof}
  We argue by contradiction.  Suppose that
  $\theta_n \colon f^{-n}(z) \lra f^{-n}(f^\ell(z))$ is a family of
  bijections as in Definition \ref{iso}.  Since each $\theta_n$
  commutes with the action of $\Gal(\Kbar/K)$, if
  $f^{-n}(f^\ell(z))$ contains an element of $K$, then so does
  $f^{-n}(z)$.

  We show by induction on $n$ that $f^{-n}(z)$ contains an element
  $b_n \in K$ for every $n \geq 0$.  For $n = 0$ we take $b_0 = z$.
  Let $n \geq 1$.  If $n \leq \ell$, then $f^{\ell - n}(z) \in K$ lies
  in $f^{-n}(f^\ell(z))$.  If $n > \ell$, then by induction
  $f^{-(n-\ell)}(z)$ contains an element of $K$, and
  $f^{-(n-\ell)}(z) \subseteq f^{-n}(f^\ell(z))$.  In either case
  $f^{-n}(f^\ell(z))$ contains an element of $K$, and therefore so
  does $f^{-n}(z)$.

  The points $b_n$ are pairwise distinct.  Indeed, if $b_n = b_{n'}$
  with $n < n'$, then
  $f^{n'-n}(z) = f^{n'-n}(f^n(b_n)) = f^{n'}(b_{n'}) = z$, so $z$ would
  be periodic.  On the other hand,
  $h_f(b_n) = h_f(z)/d^n \leq h_f(z)$ for all $n$.
  Thus $\{ b_n \}$ is an infinite set of elements of $K$ of bounded
  canonical height.  This contradicts Northcott's theorem, since
  $h_f$ differs from the Weil height by a bounded amount.
\end{proof}

We obtain the following by combining Theorem \ref{positive1} with
Proposition \ref{unb}.
\begin{corollary}\label{no}
  Let $K$ be a number field and let $f,g \in K[x]$ be indecomposable
  non-special polynomials of degree $d > 1$.  Let $C$ be a non-fibral periodic curve for $(f,g)$ that is defined
  over $K$, and let $(z_1, z_2) \in C(K)$ be a nonsingular point of
  $C$ that does not lie on any balanced periodic curve for $(f,g)$.
  Suppose that $z_1$ is not periodic under $f$ and $z_2$ is not
  periodic under $g$.  Then $T_f(z_1)$ is not $K$-isomorphic to
  $T_g(z_2)$.
\end{corollary}
\begin{proof}
  Let $C'$, $\ell$ and $\psi$ be as in Corollary \ref{psi}, with $C'$
  defined over $K$.  We have $\ell \geq 1$, since otherwise $C = C'$
  would be balanced.  By Corollary \ref{psi}, there is a point
  $(y_1, y_2) \in C'(K)$ with $\psi(y_1, y_2) = (z_1, z_2)$.  This point is not the center of
  $C'$.  Indeed, the center is fixed by $(f,g)$ by Corollary
  \ref{fixed}, so if $(y_1, y_2)$ were the center we would have
  $z_1 = y_1$ fixed by $f$ when $\psi = \psi_{\ell,0}$, or $z_2 = y_2$
  fixed by $g$ when $\psi = \psi_{0,\ell}$.  Hence
  $T_f(y_1) \cong_K T_g(y_2)$ by Theorem \ref{positive-gen}.  Note
  that $\cong_K$ is an equivalence relation.

  Suppose that $\psi = \psi_{\ell,0}$, so that $z_1 = f^\ell(y_1)$ and
  $z_2 = y_2$.  The point $y_1$ is not periodic, since otherwise $z_1$
  would be.  If $T_f(z_1) \cong_K T_g(z_2)$, then
  \[ T_f(f^\ell(y_1)) = T_f(z_1) \cong_K T_g(z_2) = T_g(y_2) \cong_K
    T_f(y_1), \] which contradicts Proposition \ref{unb}.  The case
  $\psi = \psi_{0,\ell}$ is the same with the roles of $f$ and $g$
  exchanged.
\end{proof}

\begin{remark}
  The hypothesis that $z$ is not periodic cannot be dropped from
  Proposition \ref{unb}.  Let $f \in K[x]$ be an odd polynomial and
  let $z \in K$ satisfy $f(z) = -z$, so that $z$ is periodic.  Since
  $\sigma(x) = -x$ commutes with $f$, the maps $\theta_n(w) = -w$ give
  $T_f(z) \cong_K T_f(-z) = T_f(f(z))$.  Note that the point
  $(z, f(z))$ lies on the curve $y = f(x)$, which is periodic but not
  balanced for $(f,f)$.  It also lies on the curve $y = -x$, which is
  a balanced periodic curve for $(f,f)$.
\end{remark}

  \section{Non-isomorphism theorems}\label{2}

  We will now prove some non-isomorphism theorems.  We start with one
  that applies only in a very special case.

  \begin{theorem}\label{simple}
  Let $K$ be a number field and let $f(x) = x^d + c \in K[x]$ with
  $d > 1$.  Suppose that $0$ is not preperiodic under $f$.  Let
  $z_1 \not= z_2$ be elements of $K$.  Then $T_f(z_1)$ and $T_f(z_2)$ are not
  $K$-isomorphic.
  \end{theorem}
  \begin{proof}
    We argue by contradiction.  Suppose that $T_f(z_1)$ and $T_f(z_2)$ are
    isomorphic.  Then we have $K(f^{-m}(z_1)) = K(f^{-m}(z_2))$ for all
    $m$.  Since $f$ is not post-critically finite, by \cite[Theorem 5]{BIJ} there are infinitely
    many primes $\fp$ of $K$ that ramify in $K(f^{-\infty}(z_1))$.
    Thus, there is a prime $\fp$ of $K$ that ramifies in
    $K(f^{-\infty}(z_1))$  such that
   \begin{itemize}
   \item $|z_1|_\fp, |z_2|_\fp, |c|_\fp \leq 1$;
    \item $\fp \cap \Z$ does not divide $d$; and 
     \item $\fp$ does not divide $z_1-z_2$.
   
   \end{itemize}

   Let $n$ be the smallest positive integer such that $\fp$ ramifies
   in $K(f^{-n}(z_1))$.  Since $K(f^{-m}(z_1)) = K(f^{-m}(z_2))$ for all
   $m$, the integer $n$ is also the smallest positive integer such that
   $\fp$ ramifies in $K(f^{-n}(z_2))$.  Applying \cite[Proposition
   3.1]{BT1} to $z_1$ and to $z_2$, we obtain $\fp \mid f^n(0) - z_1$
   and $\fp \mid f^n(0) - z_2$.  Hence $\fp \mid z_1 - z_2$, a
   contradiction.
  \end{proof}

  We will now work towards proving Theorem \ref{non-iso}.  The proof
  uses ramification as in the proof of Theorem \ref{simple}.  The
  strategy is similar to that of \cite{BT1, BT2} (see also \cite{WNT,
    QuadFin}).

  We will use the following form of Vojta's conjecture
  for $K$~\cite[Conjecture 3.4.3]{VojtaBook}.

\begin{conjecture}[Vojta]\label{Vojta}
  Let $V$ be a smooth projective variety over a number field. Let $\cK$ be the
  canonical divisor of $V$ and let $A$ be an ample
  divisor, with associated height functions $h_\cK$ and $h_A$.  For any
  $\epsilon>0$, there is a proper Zariski-closed $X_\epsilon\subset V$
  and a constant $C_\epsilon=C_\epsilon(V,K,A)$ such that
\[
h_{\cK}(x)\leq \epsilon\, h_A(x)+C_\epsilon
\]
for all $x\in V(K)\setminus X_\epsilon(K)$.
\end{conjecture}

We will also use the following notation. For a prime $\fp$ in a number
field $K$ with ring of integers $\fo_K$, we define
\[ N_\fp = \frac{1}{[K:\Q]} \log |\fo_K/ \fp|  \]

We also use the $abc$-conjecture.  First, we need a little notation.  For $z_1,\dots,z_n\in K^\times$, we define
\begin{equation*}
I(z_1,\dots,z_n)=\{\text{primes }\fp\text{ of }\fo_K\mid v_\fp(z_i)\neq v_\fp(z_j)\text{ for some }i,j \}
\end{equation*}
and
\begin{equation*}
\rad(z_1,\dots,z_n)=\sum_{\fp\in I(z_1,\dots,z_n)} N_\fp.
\end{equation*}
With this notation, we assume the $abc$-conjecture as follows.

\begin{conjecture}\label{abc}
Let $K$ be a number field. For any $\epsilon>0$, there exists a
constant $C_{K,\epsilon}$ such that for all $a,b,c\in K^*$ with
$a+b=c$, we have
\[h(a,b,c)<(1+\epsilon)\rad(a,b,c)+C_{K,\epsilon}.\]
\end{conjecture}

Following \cite{Keping, BT2}, for $a, b \in K$, we define
\[ h^0_{\gcd}(a, b) = \sum_{\text{primes $\fp$ in $\fo_K$}}
  N_\fp \max(\min(v_{\fp}(a), v_\fp(b)), 0). \]

Note that when $a, b \in \Z$, we have $h^0_{\gcd}(a,
b) = \log \gcd(a, b)$.

We begin with a lemma, based on work of Huang \cite[Theorem 2.9]{Keping} and
Xie \cite[Theorem 0.1]{DML}.

\begin{lemma}\label{from-Keping}
  Suppose that the Vojta conjecture for blow-ups of $\bP^1 \times \bP^1$ holds.
Let $f$ and $g$ be two polynomials in $K[x]$ with $\deg f  = \deg g =
d > 1$, and let $(z_1, z_2) \in
\Aff^1 \times \Aff^1_K$ be a point that does not lie on any curve that is periodic under
$(f,g)$.  Then for any $\gamma_1, \gamma_2 \in K$ such that $\gamma_1$
is not preperiodic under $f$ and any $\epsilon > 0$, we have
\begin{equation*}
  h^0_{\gcd}(f^n(\gamma_1) - z_1, g^n(\gamma_2) - z_2) \leq \epsilon d^n h_f(\gamma_1)
\end{equation*}
for all sufficiently large $n$.
\end{lemma}
\begin{proof}
  Let $P_n = (f^n(\gamma_1), g^n(\gamma_2))$ and let
  $\mathcal{O} = \{ P_n : n \geq 0 \}$.  Since $\gamma_1$ is not
  preperiodic under $f$, the points $P_n$ are pairwise distinct.  Note
  also that $z_1$ is not exceptional for $f$, that is, its backward
  orbit is infinite.  Indeed, an exceptional point of a polynomial is
  periodic, and if $z_1$ were periodic, then the fibral curve
  $\{z_1\} \times \Aff^1$ would be periodic under $(f,g)$ and would
  contain $(z_1, z_2)$, contrary to hypothesis.  Likewise, $z_2$ is not
  exceptional for $g$.

  \emph{Case 1: $\mathcal{O}$ is Zariski dense in $\Aff^2$.}  We claim
  that every proper Zariski closed subset $Y$ of $\Aff^2$ contains
  $P_n$ for only finitely many $n$, so that $(P_n)$ is generic in the
  sense of \cite{Keping}.  Suppose not.  By Xie's proof of the
  dynamical Mordell--Lang conjecture for polynomial endomorphisms of
  $\Aff^2$ \cite[Theorem 0.1]{DML}, the set of $n$ with $P_n \in Y$
  then contains an infinite arithmetic progression
  $\{ r + kN : k \geq 0 \}$.  Let $Z$ be the Zariski closure of
  $\{ P_{r + kN} : k \geq 0 \}$, which is contained in $Y$.  Every
  $P_n$ with $n \geq r$ lies in
  $\bigcup_{j=0}^{N-1} (f^j, g^j)(Z)$, which is a proper Zariski closed
  subset of $\Aff^2$ since each $(f^j, g^j)$ is a finite map.  This
  contradicts the density of $\mathcal{O}$.  Hence \cite[Theorem
  2.9]{Keping} applies, and for every $\epsilon' > 0$ there is a
  constant $C$ such that
  \[ h^0_{\gcd}(f^n(\gamma_1) - z_1, g^n(\gamma_2) - z_2) \leq
    \epsilon' d^n + C \]
  for all $n$.  Since $h_f(\gamma_1) > 0$, taking
  $\epsilon' = \epsilon h_f(\gamma_1)/2$ gives the desired bound for
  all sufficiently large $n$.

  \emph{Case 2: $\mathcal{O}$ is not Zariski dense.}  Let $Z$ be the
  Zariski closure of $\mathcal{O}$.  It is a finite union of points and
  irreducible curves, and $(f,g)(Z) \subseteq Z$.  Let $\mathcal{W}$ be
  the set of curves in $Z$ that contain $P_n$ for infinitely many $n$.
  Since the $P_n$ are distinct, $\mathcal{W}$ is nonempty, and for all
  sufficiently large $n$, the point $P_n$ lies in some member of
  $\mathcal{W}$.  If $W \in \mathcal{W}$, then $W$ contains infinitely
  many points of the form $P_n = (f,g)(P_{n-1})$ with $P_{n-1}$ in some
  member $W'$ of $\mathcal{W}$, so $W = (f,g)(W')$.  Thus $(f,g)$
  induces a surjective, hence bijective, map from the finite set
  $\mathcal{W}$ to itself, and so every $W \in \mathcal{W}$ is periodic
  under $(f,g)$.  Write $\mathcal{W} = \{ W_1, \dots, W_s \}$.  By
  hypothesis, none of the $W_j$ contains $(z_1, z_2)$.

  It remains to show that $h^0_{\gcd}(x - z_1, y - z_2)$ is bounded for
  $(x,y) \in W_1 \cup \dots \cup W_s$.  Let $F_j \in K[x,y]$ define
  $W_j$, so that $F_j(z_1, z_2) \not= 0$, and write
  \[ F_j(x,y) - F_j(z_1, z_2) = (x - z_1) A_j(x,y) + (y - z_2)
    B_j(x,y) \]
  with $A_j, B_j \in K[x,y]$.  Let $S$ be the finite set of primes
  $\fp$ such that some coefficient of some $F_j$, $A_j$ or $B_j$ is not
  $\fp$-integral, or $z_1$ or $z_2$ is not $\fp$-integral, or $\fp$
  divides some $F_j(z_1, z_2)$.  Let $(x,y) \in W_j$ and suppose that
  $\min(v_\fp(x - z_1), v_\fp(y - z_2)) > 0$.  If $\fp \notin S$, then
  $x$ and $y$ are $\fp$-integral, and the displayed identity gives
  $v_\fp(F_j(z_1, z_2)) > 0$, which is impossible.  If $\fp \in S$,
  then $|x|_\fp$ and $|y|_\fp$ are bounded in terms of $|z_1|_\fp$ and
  $|z_2|_\fp$, so $|A_j(x,y)|_\fp$ and $|B_j(x,y)|_\fp$ are bounded, and
  the identity bounds $\min(v_\fp(x - z_1), v_\fp(y - z_2))$ by a
  constant depending only on $\fp$.  Hence
  $h^0_{\gcd}(f^n(\gamma_1) - z_1, g^n(\gamma_2) - z_2)$ is bounded for
  all sufficiently large $n$, and the lemma follows.
\end{proof}

\begin{lemma}\label{sum}
   Suppose that the Vojta conjecture for blow-ups of $\bP^1 \times \bP^1$ holds.
Let $f$ and $g$ be two polynomials in $K[x]$ with $\deg f  = \deg g =
d > 1$, and let $(z_1, z_2) \in
\Aff^1 \times \Aff^1_K$ be a point that does not lie on any curve that is periodic under
$(f,g)$.  Then for any $\gamma_1, \gamma_2 \in K$ such that $\gamma_1$
is not preperiodic under $f$ and $\gamma_2$ is not preperiodic under
$g$, and any $\epsilon > 0$, we have
\begin{equation}\label{gcd-ep}
  \sum_{m=1}^n h^0_{\gcd}(f^n(\gamma_1) - z_1, g^m(\gamma_2) - z_2) \leq \epsilon d^n h_f(\gamma_1)
\end{equation}
for all sufficiently large $n$.
\end{lemma}
\begin{proof}
  For all $m$, we have
  \[
  h^0_{\gcd}(f^n(\gamma_1) - z_1, g^m(\gamma_2) -
  z_2) \leq h(g^m(\gamma_2) - z_2) \leq d^m h_g(\gamma_2) + O(1). \]
Hence, for any $\ell$, we have
\[ \sum_{m = 1}^{n-\ell}  h^0_{\gcd}(f^n(\gamma_1) - z_1, g^m(\gamma_2) -
  z_2) \leq \sum_{i=0}^{n-\ell -1} \frac{1}{d^i}  d^{-\ell} d^n h_g(\gamma_2) + O(n)  \leq 2 d^{-\ell} d^n h_g(\gamma_2) + O(n). \]
Since $h_f(\gamma_1), h_g(\gamma_2) > 0$, we see then that for any $\epsilon > 0$,
there is an $\ell$ such that
\begin{equation}\label{ell}
  \sum_{m = 1}^{n-\ell}  h^0_{\gcd}(f^n(\gamma_1) - z_1, g^m(\gamma_2) -
  z_2) \leq \frac{\epsilon}{2} \frac{h_f(\gamma_1)}{h_g(\gamma_2)}
  d^n h_g(\gamma_2) = \frac{\epsilon}{2} d^n h_f(\gamma_1)
\end{equation}
for all sufficiently large $n$.
Applying Lemma \ref{from-Keping}, we see that for any $\epsilon > 0$ and
any $j=0, \dots, \ell - 1$, we have
\begin{equation}\label{rest}
  \begin{split}
h^0_{\gcd}(f^n(\gamma_1)  - z_1, g^{n-j}(\gamma_2) -
  z_2) 
  & = h^0_{\gcd}(f^{n-j}(f^j(\gamma_1)) - z_1, g^{n-j}(\gamma_2) -
  z_2) \\
  & \leq \frac{\epsilon}{2 \ell} d^{n-j} h_f(f^j(\gamma_1))\\
  &= \frac{\epsilon}{2 \ell} d^n h_f(\gamma_1)  
\end{split}
\end{equation}
for all sufficiently large $n$.  Combining \eqref{ell} and \eqref{rest} gives \eqref{gcd-ep}.  
\end{proof}

\begin{proposition}\label{ramify}
   Suppose that the Vojta conjecture for blow-ups of $\bP^1 \times
   \bP^1$ and the $abc$-conjecture hold.
   Let $f, g \in K[x]$ be two polynomials of degree $d>1$, and let $(z_1, z_2) \in \Aff_K^2$
  be a point that does not lie on a curve that is periodic under $(f,g)$.    Suppose that $f$ is not
  post-critically finite and that neither $z_1$ nor $z_2$ is
  post-critical.   Then for all sufficiently large $n$, there is a
  prime $\fp_n$ of $K$ such that $\fp_n$ ramifies in
  $K(f^{-n}(z_1))$ but does not ramify in  $K(g^{-n}(z_2))$.
 \end{proposition}
 \begin{proof}
   Since $f$ is not post-critically finite, there is a critical point
   $\gamma$ of $f$ that is not preperiodic.
  By Propositions 3.1 and 3.2 of \cite{BT1}, it suffices to show that
  for all sufficiently large $n$, there is a prime $\fp_n$ such that
  $v_{\fp_n}(f^n(\gamma) - z_1) = 1$ and $v_{\fp_n}(g^m(\gamma') -
  z_2) = 0$ for all $0 < m \leq n$ for any critical point $\gamma'$ of
  $g$.   By \cite[Lemma 4.2]{BT1} (which assumes the
  $abc$-conjecture), we see that for any $\delta > 0$,
  we have
  \[ \sum_{v_\fp(f^n(\gamma) - z_1)) = 1} N_\fp \geq
    (d-\delta)d^{n-1} h_f(\gamma). \]
  Choosing $\delta = 1$, we obtain
  \begin{equation}\label{delta=1}
    \sum_{v_\fp(f^n(\gamma) - z_1)) = 1} N_\fp \geq
    d^{n-1} h_f(\gamma) \geq \frac{1}{d} d^n h_f(\gamma).
  \end{equation}
  Let $S$ be the set of primes $\fp$ such that $\fp$ divides
  $g^m(\gamma') - z_2$ for some $m \geq 1$ and some critical point
  $\gamma'$ of $g$ that is preperiodic under $g$.  Each such $\gamma'$
  has finite forward orbit, and $g^m(\gamma') \not= z_2$ since $z_2$
  is not post-critical, so $S$ is finite.  Choosing
  $\epsilon < \frac{1}{2 d \deg g}$ and applying Lemma \ref{sum} to
  each critical point $\gamma'$ of $g$ that is not preperiodic, we see
  that for all sufficiently large $n$, we have
\begin{equation}\label{prime}
  \sum_{\substack{\text{critical points $\gamma'$ of $g$} \\
      \text{not preperiodic}}}  \left( \sum_{m=1}^n h^0_{\gcd}
  (f^n(\gamma) - z_1, g^m(\gamma') - z_2) \right) \leq (\deg g - 1)\,
  \epsilon\, d^n h_f(\gamma) < \frac{1}{2d} d^n h_f(\gamma).
\end{equation}
Moreover, $\sum_{\fp \in S} N_\fp$ is bounded independently of $n$,
so it is less than $\frac{1}{2d} d^n h_f(\gamma)$ for all
sufficiently large $n$.  Combining equations \eqref{delta=1} and
\eqref{prime}, we see that for
all sufficiently large $n$, there is a prime $\fp_n$ such that
  $v_{\fp_n}(f^n(\gamma) - z_1) = 1$ and $v_{\fp_n}(g^m(\gamma') -
  z_2) = 0$ for all $0 < m \leq n$ for any critical point $\gamma'$ of
  $g$, as desired, and our proof is complete.  
\end{proof}
 
 Now we are ready to prove Theorem \ref{non-iso}.

 \begin{proof}[Proof of Theorem \ref{non-iso}]
   We will suppose that $T_f(z_1) \cong_K T_g(z_2)$ and derive a contradiction,
   using Proposition \ref{ramify}.  We first note that it follows that
   for any $k$ and any non-periodic $z'_1 \in f^{-k}(z_1)$, there is a
   $z'_2 \in g^{-k}(z_2)$ such that
   $T_f(z'_1) \cong_{K(z'_1)} T_g(z'_2)$.

   The number of points in $f^{-n}(z_1)$ must go to infinity as $n$ goes
   to infinity since $f$ is not post-critically finite and therefore
   not conjugate to a monomial.  Thus, the number of points in
   $g^{-n}(z_2)$ must go to infinity as $n$ goes to infinity, or clearly
   $T_f(z_1)$ is not isomorphic to $T_g(z_2)$.  Since $f$ and $g$ each
   have finitely many critical points and $f^{-n}(z_1)$ and $g^{-n}(z_2)$
   each contain at most 1 periodic point for any $n$, it follows that
   if $T_f(z_1) \cong_K T_g(z_2)$, then there is some $k$, some finite
   extension $K'$ of $K$, and some $z'_1 \in f^{-k}(z_1) \cap K'$,
   $z'_2 \in g^{-k}(z_2) \cap K'$ such that
   \begin{enumerate}
   \item[(i)] $z'_1$ is not postcritical for $f$;
   \item[(ii)] $z'_2$ is not postcritical for $g$;
   \item [(iii)] $z'_1$ is not periodic under $f$;
   \item [(iv)] $z'_2$ is not periodic under $g$; and
     \item [(v)] $T_f(z'_1) \cong_{K'} T_g(z'_2)$.  
   \end{enumerate}

 We may thus assume that $\deg f = \deg g$ since otherwise
 $f^{-n}(z'_1)$ has a different number of points than
 $g^{-n}(z'_2)$.  We see also that $(z'_1, z'_2)$ does not lie
on a curve that is periodic under $(f,g)$.  Indeed, it does not lie on
a fibral periodic curve by (iii) and (iv).  If
$(z'_1, z'_2) \in W$ for $W$ a non-fibral periodic curve of $(f,g)$, then
$(z_1, z_2) \in (f,g)^k(W)$ for $(f,g)^k(W)$ a non-fibral periodic
curve of $(f,g)$, contrary to hypothesis.  Thus, we may apply
Proposition \ref{ramify} over $K'$ to
conclude that for all sufficiently large $n$, we have
$K'(f^{-n}(z'_1)) \not= K'(g^{-n}(z'_2))$, which means that
$T_f(z'_1)$ is not $K'$-isomorphic to $T_g(z'_2)$, a contradiction, and
our proof is complete.

 \end{proof}

 Combining Theorem \ref{positive1}, Corollary \ref{no}, and Theorem
 \ref{non-iso} gives the following.  
 \begin{corollary}\label{yes}
   Suppose that the Vojta conjecture for blow-ups of
   $\bP^1 \times \bP^1$ and the $abc$ conjecture hold.  Let $K$ be a
   number field and let
   $f, g \in K[x]$ be two indecomposable non-PCF polynomials with
   $\deg f, \deg g > 1$.  Let $z_1, z_2 \in K$ be non-periodic, and
   suppose that every non-fibral periodic curve for $(f,g)$ through
   $(z_1, z_2)$ is defined over $K$ and nonsingular at $(z_1, z_2)$.
   Then $T_f(z_1) \cong_K T_g(z_2)$ if and only if $(z_1,z_2)$ lies on a balanced
   periodic curve for $(f,g)$.
 \end{corollary}
 \begin{proof}
Note that non-PCF polynomials are non-special.  If $(z_1,z_2)$ lies
on a balanced curve, then $(z_1, z_2)$ is not its center, since the
center is fixed by $(f,g)$ by Corollary \ref{fixed} and $z_1$ is not
periodic; hence $T_f(z_1) \cong_K T_g(z_2)$ by Theorem
\ref{positive-gen}.  If
$(z_1,z_2)$ does not lie on a non-fibral periodic curve, then $T_f(z_1)$ and $T_g(z_2)$
are not $K$-isomorphic by Theorem \ref{non-iso}.  Likewise if $(z_1,z_2)$ lies
on a periodic curve that is not balanced then  $T_f(z_1)$ and $T_g(z_2)$
are not isomorphic by Corollary \ref{no}.  
 \end{proof}
 
 \section{Structure of iterated Galois groups}\label{3}

Let $z_1 \in K$ and let $f$ be a polynomial of degree $d > 1$ over $K$. We
let
\[ K_\infty(f,z_1)= \bigcup_{n=1}^\infty K(f^{-n}(z_1)). \]
If $T_f(z_1) \cong_K T_g(z_2)$, then clearly  $K_\infty(f,z_1) =
K_\infty(g,z_2)$.   (Note, on the other hand, that if $f(x) = x^3 - 4x$,
then $K_\infty(f,0) = K_\infty(f,2)$ although $T_f(0)$ and $T_f(2)$
are clearly not isomorphic.)

A question of \cite{Quest} suggests that if $z_1,z_2 \in K$ and $(z_1,z_2)$
does not lie on a curve that is periodic under $(f,g)$, then the
fields $K_\infty(f,z_1)$ and $K_\infty(g,z_2)$ are very different.  In particular, one expects
that
\[ [K_\infty(f,z_1): K_\infty(f,z_1) \cap K_\infty(g,z_2)] = \infty.\]

We will prove the following.

\begin{theorem}\label{inf}
  Let $K$ be a number field. 
  Let $f(x) = x^d + c$, where $c \in \fo_K$ is not a unit and $d >1$,
  and suppose that $f$ is not post-critically finite.  Let $g \in K[x]$
  be any polynomial.  Then either
  $K_\infty(f,0) \subseteq K_\infty(g,0)$ or
  $[K_\infty(f,0) : K_\infty(f,0) \cap K_\infty(g,0)]$ is infinite.
\end{theorem}

Our proof makes use of structural theorems on
$\Gal(K_\infty(f,0)/K)$.  

\begin{lemma}\label{easy}
  Let $G$ be a group and let $X$ and $Y$ be normal subgroups of $G$.
  If $X \cap Y = \{ e \}$, then $xy=yx$ for all $x \in X$, $y \in Y$.
 \end{lemma}
 \begin{proof}
   Let $x \in X$, $y \in Y$.  Then $(xyx^{-1})y^{-1} \in Y$ since $Y$
   is normal and $x (yx^{-1} y^{-1}) \in X$ since $X$ is normal.  Thus
       $xy x^{-1}y^{-1} = e$ since $X \cap Y = \{ e \}$, and therefore
       we have $xy = yx$.  
 \end{proof}

\begin{definition}\label{wreath} Let $A$ and $B$ be groups acting on the finite sets
  $\{1,\dots, \ell\}$ and $\{1,\dots,d\}$ respectively. We denote the
  \emph{wreath product} of $A$ by $B$ as $A[B]$, and define it by its
  action on $\{1,\dots, \ell \} \times\{1,\dots,d\}$ as follows. We write
  $\sigma\in A[B]$ as $(\sigma;\tau_1,\dots,\tau_\ell)$ where
  $\sigma\in A,$ and $ \tau_1,\dots,\tau_\ell \in B.$  We then let
  $\sigma(i,j)=(\sigma(i),\tau_i(j))$.

  We define $\pi_A$ to be the natural projection of $A[B]$ onto
  $A$ given by $\pi_A(\sigma; \tau_1, \dots, \tau_\ell) = \sigma$.  
\end{definition}

\begin{definition}
  Let $G \subseteq A[B]$, where $A[B]$ is as in Definition
  \ref{wreath}. We say that $G$ is {\em weakly branch independent} if
  for any $i, i' \in \{1, \cdots, \ell\}$ with $i \not= i'$, there is
  a $g = (e; \tau_1, \dots, \tau_\ell) \in G \cap \ker \pi_A$ such that
  $\tau_{i'}(j) = j$ for all $j \in \{1, \dots, d\}$ and
  $\tau_i(j) \not= j$ for at least one $j \in \{1, \dots, d\}$.  (In
  other words, $\tau_{i'}$ acts trivially on $\{1, \dots, d\}$ and
  $\tau_i$ does not act trivially on $\{1, \dots, d\}$).
 \end{definition}
 
\begin{lemma}\label{general}
  Let $G$ be a subgroup of $A[B]$ that is weakly branch independent.
  Then for any normal subgroup $X \not= \{ e \}$ of $G$, we have
  $X \cap \ker \pi_A \not= \{ e \}$.
 \end{lemma}
 \begin{proof}
   By Lemma \ref{easy}, it will suffice to show that for any
   $g \in G \setminus \ker \pi_A$, there is an
   $h \in \ker \pi_A \cap G$ such that $gh \not= hg$.  We write $g$ as
   $(\sigma; \tau_1, \dots, \tau_\ell)$.  Since $g \notin \ker \pi_A$,
   there is some $i$ such that $\sigma(i) \not= i$.  We write
   $i' = \sigma(i)$. Since $G$ is weakly branch independent,
   there is an element $h= (e; h_1, \dots, h_\ell) \in G \cap \ker \pi_A$
   such that $h_{i'}(j) = j$ for all $j \in \{1, \dots, d\}$ and
   $h_i(j) \not= j$ for some $j \in \{1, \dots, d\}$.  We write
   $j' = h_i(j)$.  Then $gh(i,j) = (\sigma(i), \tau_i(j') ) = (i', \tau_i(j'))$ and
   $hg(i,j) = h(\sigma(i), \tau_i(j)) = (i', \tau_i(j))$.
   Since $j' \not= j$ and $\tau_i$ is injective, we have $gh \not= hg$, as desired.
  \end{proof}

  We now apply Lemma \ref{general} to show that iterated Galois groups
  with a certain property do not have any nontrivial finite normal subgroups.
  First, we introduce a little notation and recall the connection
  between iterated Galois groups and wreath actions, following
  \cite[Lemma 2.4]{JKMT} and \cite[Lemma 4.1]{Odoni}. Let
  $f \in K[x]$ be a polynomial of degree $d > 1$ and let
  $z_1 \in K$ be a point that is not post-critical for $f$. For any
  $n$, we let $K_n$ denote $K(f^{-n}(z_1))$ and
  $G_n = \Gal(K(f^{-n}(z_1))/K)$.  Choose any numbering of the
  elements of $f^{-n}(z_1)$.  This gives an action of $G_n$ on the
  set $\{1, \dots, d^n\}$.  For each $\gamma \in f^{-n}(z_1)$,
  choose a numbering for the elements of $f^{-1}(\gamma)$.  This gives
  an action of $G_{n+1}$ on pairs $(i,j)$, where
  $i \in \{ 1, \dots, d^n \}$ and $j \in \{1, \dots, d \}$, such that
  $G_{n+1} \subseteq G_n[S_d]$.  We note also that $G_{n+1} \cap \ker
  \pi_{G_n}$ is simply $\Gal(K_{n+1}/K_n)$ with its natural action
  on the tuples $(i,j)$ coming from our numbering system.  We let
  $G_\infty(f,z_1)$ denote $\varprojlim_{n} G_n = \Gal(K_\infty(f,z_1)/K)$.

  \begin{proposition}\label{branch}
    Let $f \in K[x]$ have degree $d > 1$.  Let $z_1$ be a point in $K$
    that is not post-critical for $f$.  Let $G_n$ be as above.
    Suppose that there are infinitely many $n$ such that $G_{n+1}$
    is weakly branch independent in $G_n[S_d]$.  Then $G_\infty(f,z_1)$ has
    no nontrivial finite normal subgroups.
  \end{proposition}
  \begin{proof}
    Let $N$ be a nontrivial normal subgroup of $G_\infty(f,z_1)$; we
    will show that $N$ is infinite.  For each $n$, the group $G_n$ is simply the image of
    $G_\infty(f,z_1)$ under restriction from $K_\infty$ to $K_n$.  We
    let $N_n$ denote the image of $N$ in $G_n$, and we let
    $\rho_n: G_{n+1} \lra G_n$ be defined by restriction as
    $\rho_n(g) = g |_{K_n}$.  Then $G_n = \rho_n(G_{n+1})$ and
    $\ker \rho_n = G_{n+1} \cap \ker \pi_{G_n}$.  For all sufficiently large $n$,
    we have $N_{n+1} \not= \{ e \}$, so applying Lemma \ref{general}
    we see that for any sufficiently large $n$ such that
    $G_{n+1}$ is weakly branch independent in $G_n[S_d]$, we
    have $\ker \rho_n \cap N_{n+1} \not= \{ e \}$, so
    $\#N_{n+1} > \#N_n$.  Since there are infinitely many such $n$ by
    hypothesis, $N$ must be infinite.
    
  \end{proof}

  We say that a group is {\em normality large} if it has no
  nontrivial finite normal subgroups.  We are now able to prove that
  some iterated Galois groups are normality large.  
  \begin{lemma}\label{index}
    Let $f(x) = x^d + c$ be a polynomial that is not post-critically
    finite.  Let $K$ be a number field with $c \in K$, let $\alpha \in K$, let $L = K(f^{-n}(\alpha))$ for some
    $n$, and suppose that $\Gal(K_\infty(f,\alpha)/L)$ has no
    nontrivial finite normal subgroups.  Then
    $\Gal(K_\infty(f,\alpha)/K)$ also has no nontrivial finite normal
    subgroups.
  \end{lemma}
  \begin{proof}
    Let $H$ denote $\Gal(K_\infty(f,\alpha)/L)$, and let $G$ denote
    $\Gal(K_\infty(f,\alpha)/K)$.  Suppose that $N$ is a nontrivial finite
    normal subgroup of $G$.  Then $N \cap H$ is a finite normal
    subgroup of $H$, so $N \cap H = \{ e \}$.  Since $L/K$ is Galois,
    $H$ is normal in $G$, so $N$ commutes with every element of $H$ by
    Lemma \ref{easy}.  Since $N$ is nontrivial and $N \cap H = \{ e \}$,
    the group $N$ does not fix $L = K(f^{-n}(\alpha))$ pointwise.  Thus,
    there are some $\beta_1 \not= \beta_2$ in $f^{-n}(\alpha)$ and some
    $\sigma \in N$ such that $\sigma \beta_1 = \beta_2$.  Since $f$ has
    coefficients in $K$, we have $\sigma f = f \sigma$, so $\sigma$ sends $f^{-m}(\beta_1)$ to
    $f^{-m}(\beta_2)$ for all $m$.  Since $\sigma$ commutes with every
    element of $H$, we have $\sigma \tau \gamma = \tau \sigma \gamma$
    for any $\tau \in H$ and any $\gamma \in f^{-m}(\beta_1)$.  Thus, $\sigma$ gives an
    isomorphism between the actions of $\Gal({\overline L}/L)$ on
  the trees $T_f(\beta_1)$ and $T_f(\beta_2)$ so we have $T_f(\beta_1)
  \cong_L T_f(\beta_2)$, which contradicts Theorem \ref{simple}.  
  \end{proof}

  \begin{lemma}\label{compositum}
    Let $K$ be a number field, let $f \in K[x]$, and let $\beta \in K$.
    Suppose that $f^{-n}(\beta) = \{ \beta_1, \dots, \beta_r \}$ is
    contained in $K$ for some $n$.  If the groups
    $G_\infty(f,\beta_i)$ are all normality large, then so is
    $G_\infty(f, \beta)$.
  \end{lemma}
  \begin{proof}
    Let $N$ be a finite normal subgroup of $G_\infty(f,\beta)$.  For
    each $i$, the image of $N$ under restriction to
    $K_\infty(f, \beta_i)$ is a finite normal subgroup of
    $G_\infty(f,\beta_i)$, so it is trivial.  Since $f^{-n}(\beta)
    \subseteq K$, the field $K_\infty(f,\beta)$ is the compositum of the
    fields $K_\infty(f,\beta_i)$, so $N = \{ e \}$.
  \end{proof}
  
  \begin{proposition}\label{from-Rafe}
    Let $K$ be a number field and let $f(x) = x^d + c$, where
    $c \in \fo_K$ is not a unit.  Suppose that $f$ is not post-critically finite.  Then
    $G_\infty(f,0)$ has no nontrivial finite normal subgroups.
\end{proposition}
\begin{proof}
  By Theorems 1.6 and 4.5 of \cite{HJM} (see also \cite{Rafe}), there
  is an $m$ such that for every $\beta_i \in f^{-m}(0)$
  there are infinitely many $n$ such that
  $\Gal(K(f^{-(n+1)}(\beta_i))/ K(f^{-n}(\beta_i)))$ embeds in $G_n[S_d]$ as
  $\{ e \} \times \prod_{j=1}^{d^n} C_j$, where each $C_j$ is a cyclic
  subgroup of order $d$ in $S_d$.  In particular, for these $n$ the
  group $G_{n+1}$ is weakly branch independent in $G_n[S_d]$.  Note
  that no $\beta_i$ is post-critical: if $\beta_i = f^k(0)$ for some
  $k \geq 1$, then $f^{k+m}(0) = 0$, so $f$ would be post-critically
  finite.  We let $L$ denote $K(f^{-m}(0))$ and
  let $L_\infty = \bigcup_{n=1}^\infty L(f^{-n}(0))$, which is the
  compositum of the fields $\bigcup_{n} L(f^{-n}(\beta_i))$.
  Since $L/K$ is finite, these relative Galois groups are unchanged
  over $L$ for all sufficiently large $n$.  Indeed, let
  $F = L \cap K_\infty(f, \beta_i)$.  Since $F$ is finite over $K$, we
  have $F \subseteq K(f^{-N}(\beta_i))$ for some $N$.  Since
  $K_\infty(f,\beta_i)/K$ is Galois, restriction gives an isomorphism
  $\Gal(L K_\infty(f,\beta_i)/L) \cong \Gal(K_\infty(f,\beta_i)/F)$,
  so for all $n \geq N$ we have
  \[ \Gal\bigl(L(f^{-(n+1)}(\beta_i))/L(f^{-n}(\beta_i))\bigr) \cong
    \Gal\bigl(K(f^{-(n+1)}(\beta_i))/K(f^{-n}(\beta_i))\bigr), \]
  compatibly with the embeddings into the wreath products.
  Then, for each $\beta_i$, the group $G_\infty(f, \beta_i)$ over $L$
  is normality large by Proposition \ref{branch}.  By Lemma
  \ref{compositum}, it follows that $\Gal(L_\infty/L)$ is normality
  large.  Applying Lemma \ref{index}, we see that $G_\infty(f,0)$ must
  also be normality large.
\end{proof}



 \begin{remark}
 If the $abc$-conjecture holds, then it can be shown that for any
 $f(x) = x^d + c$ for which $0$ is not preperiodic, the group $G_n(f,z_1)$ acts
 branch transitively at all but finitely many $n$ for any non-periodic
 $z_1$ (see \cite{WNT}).  We note however that if $c = 0$, and
 $z_1$ is a root of unity, then the group generated by complex
 conjugation is a normal subgroup of order 2 in
 $G_\infty(f,z_1)$.
\end{remark}

We are now ready to prove Theorem \ref{inf}.  

\begin{proof}[Proof of Theorem \ref{inf}]
  The field $K_\infty(f,0) \cap K_\infty(g, 0)$ is Galois so the subgroup
  $H$ of $G_\infty(f,0)$ that fixes it is normal.  Since
  $G_\infty(f,0)$ has no nontrivial finite normal subgroups by Proposition
  \ref{from-Rafe}, either $H$ is trivial, in which case
  $K_\infty(f,0) \subseteq K_\infty(g,0)$, or $H$ is infinite, in which case
  $[K_\infty(f,0) : K_\infty(f,0) \cap K_\infty(g,0)]$ is infinite, as
  desired.  
 \end{proof}

 \begin{example} There are many cases where it is easy to verify that
   $K_\infty(f,0)$ is not contained in $K_\infty(g,0)$.  For example, let
   $f(x) = x^2 +5$ and $g(x) = x^2 + 2$.  Then the prime 5 ramifies in
   $K_\infty(f,0)$ since the critical point 0 is periodic modulo 5
   for $f$; the prime 5 does not ramify in $K_\infty(g,0)$ since the
   critical point 0 is not periodic modulo 5 for $g$.  
 \end{example}
 \section*{Acknowledgments}
The authors thank Dragos Ghioca, Liang-Chung Hsia, and Julie Tzu-Yueh
Wang, and are particularly grateful to Fedor Pakovich and Khoa D. Nguyen.
Wayne Peng acknowledges partial support from the National Science and
Technology Council (NSTC), Taiwan, under grant NSTC 113-2115-M-008-012-MY3.

\section*{Declaration of generative AI use}
The original version of this paper was written without generative AI.
During revision, generative AI tools were used to assist with editing
and reviewing portions of the arguments. The authors take full
responsibility for the final manuscript.

\bibliographystyle{amsalpha}
\bibliography{PerBib}

\end{document}